\documentclass[11pt]{amsart}
\usepackage[T1]{fontenc}
\usepackage{lmodern}
\usepackage{microtype}
\usepackage[a4paper,hmargin=29mm,vmargin=26mm]{geometry}
\usepackage{amsmath,amssymb,mathtools,booktabs}
\usepackage{hyperref}
\newtheorem{theorem}{Theorem}[section]
\newtheorem{lemma}[theorem]{Lemma}
\newtheorem{proposition}[theorem]{Proposition}
\newtheorem{corollary}[theorem]{Corollary}
\theoremstyle{remark}
\newtheorem{remark}[theorem]{Remark}
\newcommand{\m}{\mathfrak m}
\newcommand{\len}{\ell}
\newcommand{\F}{\mathbb F}
\newcommand{\frk}{\operatorname{frk}}
\newcommand{\HH}{H^0}
\newcommand{\cO}{\mathcal O}
\newcommand{\eps}{\varepsilon}
\usepackage{enumitem}
\setlist[enumerate,1]{label=(\roman*),leftmargin=*,itemsep=1pt,topsep=3pt}
\newcommand{\proofpart}[1]{\par\noindent\textup{(#1).}\enspace}
\hypersetup{
  colorlinks=true,
  linkcolor=red,
  citecolor=green,
  urlcolor=blue
}

\title{Asymptotic behavior of generalized Hilbert-Kunz functions}
\author{Hoang Le Truong}
\address{Institute for Artificial Intelligence, University of Engineering and Technology, Vietnam National University, Hanoi, 144 Xuan Thuy Street, Cau Giay Ward, Hanoi, Vietnam}
\author{Hoang Ngoc Yen}
\address{Faculty of Mathematics, Thai Nguyen University of Education, 20 Luong Ngoc Quyen Street, Thai Nguyen, Vietnam}
\thanks{ChatGPT (OpenAI) was used in an iterative drafting process based on the authors' research notes and detailed instructions, and to assist with subsequent revisions of the manuscript. The authors take responsibility for the final manuscript.}
\date{}
\begin{document}
\begin{abstract}
For every $d\ge6$, we construct a height-two prime in an excellent $F$-finite normal Gorenstein local domain of characteristic two and dimension $d$ whose generalized Hilbert--Kunz function has order $q^6\log q$ if $d=6$ and $q^{(3d-6)/2}$ if $d\ge7$. We also construct such primes for which the normalized functions have distinct lower and upper limits. The upper limit can be finite for $d\ge12$ or infinite for $d\ge13$. The lower limit can be positive for $d\ge13$ in the former case and $d\ge19$ in the latter. In the bounded examples with positive lower limit, the ratio of the two limits can be arbitrarily large. The constructions use estimates for the distribution of the right minimal indices of a pencil of plane quartics and a periodic intersection on a Fermat septic. We also prove convergence in the extended nonnegative reals for every finitely generated module over an $F$-finite local domain of positive $F$-signature and give criteria for the limit to be finite.
\end{abstract}
\maketitle
\section{Introduction}
Let $(R,\m,k)$ be a Noetherian local ring of dimension $d$ and characteristic $p>0$. For an ideal $I$ of $R$ and $q=p^e$, let $I^{[q]}$ denote the ideal generated by the $q$th powers of the elements of $I$. We write $\ell_R(N)$ for the length of an $R$-module $N$. If $I$ is $\m$-primary, Monsky \cite[Theorem 1.8]{Monsky} proved the existence of the limit
\[
e_{\rm HK}(I)=\lim_{q\to\infty}\frac{\ell_R(R/I^{[q]})}{q^d},
\]
which is called the Hilbert--Kunz multiplicity of $I$. Throughout the paper, limits in $q$ are taken along the powers of $p$.

For an integer $e\ge0$, let ${}^{e}R$ denote the $R$-algebra obtained from $R$ by restriction of scalars along the $e$th iterate of the Frobenius endomorphism. For an $R$-module $M$, we denote by $F_R^e(M)=M\otimes_R {}^{e}R$ the $e$th iteration of the Frobenius functor, regarded as an $R$-module via the right-hand factor. Following Dao and Smirnov \cite[Section 1]{DS} (see also Epstein and Yao \cite{epsteiny}), for a finitely generated $R$-module $M$ we consider the generalized Hilbert--Kunz function
\[
f^M_{\rm gHK}(e)=\ell_R(H^0_\m(F_R^e(M)))\quad\text{and put}\quad a_e(M)=q^{-d}f^M_{\rm gHK}(e).
\]
For $M=R/I$ we write $a_e(R,I)$ for $a_e(R/I)$. Since $F_R^e(R/I)\cong R/I^{[q]}$, we have
\[
a_e(R,I)=q^{-d}\ell_R((I^{[q]}:\m^\infty)/I^{[q]}).
\]
If the limit of $a_e(M)$ exists and is finite, it is called the generalized Hilbert--Kunz multiplicity of $M$ and is denoted by $e_{\rm gHK}(M)$ (or $e_{\rm gHK}(I)$ when $M=R/I$). We use $f\asymp g$ to mean that $f$ and $g$ are bounded above and below by positive constant multiples of each other for all sufficiently large $q$.

Generalized Hilbert--Kunz functions can also be viewed in terms of the generalized Hilbert--Samuel functions studied by Polini and Xie \cite{PX14} (see Remark~\ref{rem:polini}).
Epstein and Yao \cite{epsteiny} observed that a Frobenius analogue of $j$-multiplicity requires boundedness of $\{a_e(R,I)\}$ for every ideal. Finite convergence is known for excellent equidimensional isolated singularities \cite[Theorem 1.1]{DS}. For computations see \cite{DW,BC}. For Frobenius powers of primary ideals, Trung and Truong \cite[Theorem A]{coeff} obtained nonconvergence of normalized Hilbert coefficients. Truong \cite[Theorems A and F]{nodal} recently proved Monsky's conjecture on colengths associated with thickenings of a nodal cubic and obtained a seven-dimensional hypersurface with transcendental Hilbert--Kunz multiplicity and $F$-signature. While the latter results concern the arithmetic of existing limits, we study the existence of the generalized Hilbert--Kunz limit itself. We show that $\{a_e(R,I)\}$ may tend to infinity or fail to converge even in $[0,\infty]$, also for height-two primes in normal Gorenstein domains. Our first theorem determines the growth in a family of such domains.
\begin{theorem}[see Theorem~\ref{cor:moments} and Section~\ref{subsec:growth}]\label{thm:growth}
For every integer $b\ge3$ there is an excellent $F$-finite normal Gorenstein local domain $R$ of characteristic two and dimension $b+3$ with a height-two prime $P$. For this pair, the following statements hold.
\begin{enumerate}
\item $a_e(R,P)\asymp\log q$ if $b=3$.
\item $a_e(R,P)\asymp q^{(b-3)/2}$ if $b\ge4$.
\end{enumerate}
\end{theorem}

In particular, taking $b=d-3$, we obtain in every dimension $d\ge6$ a pair $(R,P)$ as in Theorem~\ref{thm:growth} for which
\[
\liminf_{e\to\infty}a_e(R,P)=\limsup_{e\to\infty}a_e(R,P)=\infty.
\]
For the ordinary diagonals with $b=1,2$ defined in Section~\ref{sec:products}, the corresponding normalized lengths have finite limits. For the six-dimensional prime in Theorem~\ref{thm:growth}, the normalized saturation lengths of ordinary powers have a finite limit by Cutkosky \cite[Theorem 3.2]{cutkosky}. For a recent study of saturation density functions and integral representations for filtrations of graded ideals, we refer to Das and Truong \cite{DT}. Our example shows that the asymptotic behavior of ordinary powers differs from that of Frobenius powers of the same prime.

The next theorem shows that the limit need not exist even in $[0,\infty]$. We distinguish the bounded examples from those with infinite upper limit.
\begin{theorem}[see Propositions~\ref{prop:gradedexample}--\ref{prop:positive} and Corollary~\ref{cor:orders}]\label{thm:main}
Consider pairs $(R,P)$, where $R$ is an excellent $F$-finite normal Gorenstein local domain of characteristic two and dimension $d$, and $P$ is a height-two prime. The following statements hold.
\begin{enumerate}
\item For every $d\ge12$, there exists such a pair with
\[
 0=\liminf_e a_e(R,P)<\limsup_e a_e(R,P)<\infty.
\]
In these dimensions there is also a graded example over $\F_2$ with an ideal whose radical is a height-two prime and whose normalized torsion mass below every fixed linear degree cutoff tends to zero.
\item For every $d\ge13$ and every real number $K_0>1$, there exists such a pair with
\[
0<\liminf_e a_e(R,P)<\limsup_e a_e(R,P)<\infty,\qquad
\limsup_e a_e(R,P)>K_0\liminf_e a_e(R,P).
\]
\item For every $d\ge13$, there exists such a pair with
\[
 0=\liminf_e a_e(R,P)<\limsup_e a_e(R,P)=\infty.
\]
\item For every $d\ge19$, there exists such a pair with
\[
 0<\liminf_e a_e(R,P)<\limsup_e a_e(R,P)=\infty.
\]
\end{enumerate}
\end{theorem}
The constructions use the characteristic-two pencil $uz^4+w(x^2+yz)(y^2+xz)=0$ on $\mathbb P^2\times\mathbb P^1$. Monsky \cite{Line} computed its Hilbert--Kunz functions, Borevitz et al.\ \cite{BNS} studied tight closure localization, and Trung and Truong \cite[Theorems 8.2 and 9.1]{TT} obtained a central kernel index and superlinear saturation exponents. We estimate all right minimal indices. The number at least $tq$ has order $q^2t^{-4}$ for $1\le t\le\eta\sqrt q$ and small $\eta>0$ (Theorem~\ref{cor:moments}). The critical fourth moment has order $q^6\log q$. Diagonal rings convert these moments into torsion lengths. A periodic intersection on a Fermat septic selects superlinear-degree contributions on one congruence class, and another degree range yields a positive lower limit.

Recall that $I$ satisfies (LC) if $\m^{Bq}H^0_\m(R/I^{[q]})=0$ for all $q=p^e$ and some integer $B>0$ \cite{V00,vraciu,TT}. Failure of (LC) does not necessarily imply divergence of the normalized lengths. Indeed, the original quartic hypersurface has finite generalized Hilbert--Kunz multiplicity for $(x,y,z)$ by Theorem~\ref{thm:original}, although (LC) fails for this ideal by \cite[Theorem 9.1]{TT}.

In contrast to the preceding examples, we prove the following existence result under a positivity hypothesis on the $F$-signature.
\begin{theorem}[see Theorem~\ref{thm:series}]\label{thm:intropositive}
Let $R$ be an $F$-finite local domain of positive $F$-signature (equivalently, a strongly $F$-regular local domain). For every finitely generated $R$-module $M$, the following statements hold.
\begin{enumerate}
\item The sequence $a_e(M)$ converges in $[0,\infty]$.
\item If $\liminf_e a_e(M)$ is finite, the limit is given by a convergent series in terms of the $F$-signature and successive complements to free summands of Frobenius pushforwards.
\end{enumerate}
\end{theorem}
Section 2 proves Theorem~\ref{thm:intropositive} and gives criteria for finite convergence. Sections 3 and 4 establish the distribution estimates and prove Theorem~\ref{thm:growth}. Section 5 constructs the nonconvergent examples and proves Theorem~\ref{thm:main}, and Section 6 studies limiting distributions and polarizations.

\section{Frobenius decompositions and convergence}
For an $F$-finite local domain $(R,\m,k)$ of dimension $d$, put $\alpha=\log_p[k:k^p]$ and $r=p^{d+\alpha}$. We denote by $F_*^eN$ the restriction of scalars along the $e$th Frobenius endomorphism. The rank of $F_*R$ is $r$. If $L$ has finite length, then $\ell_R(F_*^e L)=p^{e\alpha}\ell_R(L)$. For a finitely generated module $M$ put
\[
\lambda_M(N)=\ell_R(H^0_\m(M\otimes_R N)).
\]
This invariant is nonnegative and additive on direct sums. The projection formula gives $M\otimes_R F_*^eR\cong F_*^e(F_R^eM)$. Since $\m^{[q]}$ and $\m$ have the same radical, we have $H^0_\m(F_*^eN)\cong F_*^eH^0_\m(N)$. In particular,
\[a_e(M)=r^{-e}\lambda_M(F_*^eR).\]
\subsection{Positive \texorpdfstring{$F$}{F}-signature}
\begin{theorem}\label{thm:series}
Let $R$ be an $F$-finite local domain with $s(R)>0$ and let $\lambda$ be a nonnegative real-valued invariant of finitely generated modules, additive on direct sums. Set $C_0=R$ and choose decompositions $F_*C_j\cong R^{\oplus b_{j+1}}\oplus C_{j+1}$, where $C_{j+1}$ has no free direct summand. Then
\[
\lim_{e\to\infty}r^{-e}\lambda(F_*^e R)=s(R)\sum_{j\ge0}r^{-j}\lambda(C_j)\quad\text{in }[0,\infty].
\]
\end{theorem}
\begin{proof}
Write $a'_i=\frk(F_*^iR)$ and $s_i=a'_i/r^i$. Free rank is additive on direct sums since it is the rank of the evaluation pairing $(N/\m N)\times(N^*/\m N^*)\to k$, where $N^*=\operatorname{Hom}_R(N,R)$.

Induction gives $F_*^eR\cong\bigoplus_{j=0}^e C_j^{\oplus a'_{e-j}}$. Indeed, applying $F_*$ to this decomposition gives free rank $\sum_{j=0}^e b_{j+1}a'_{e-j}=a'_{e+1}$ and remaining summands $C_{j+1}^{\oplus a'_{e-j}}$. Hence, with $v_j=r^{-j}\lambda(C_j)$,
\[
A_e:=r^{-e}\lambda(F_*^eR)=\sum_{j=0}^e s_{e-j}v_j.
\]
By \cite[Theorem 4.9]{Tucker}, $s_i\to s(R)$, and positivity characterizes strong $F$-regularity by \cite[Theorem 0.2]{AL} (see also \cite[Theorem 4.16(iii)]{Tucker}). For every $N$, nonnegativity gives $\liminf_e A_e\ge s(R)\sum_{j=0}^N v_j$. If the series diverges, $A_e\to+\infty$. Otherwise, extend $s_i$ by zero for $i<0$ and use $0\le s_i\le1$ to apply dominated convergence to the series.
\end{proof}
\begin{proof}[Proof of Theorem~\ref{thm:intropositive}]
\proofpart{i} Apply Theorem~\ref{thm:series} to $\lambda_M$, using $a_e(M)=r^{-e}\lambda_M(F_*^eR)$.
\proofpart{ii} By (i), finiteness of the lower limit implies finiteness of the limit. Since $s(R)>0$, the series in Theorem~\ref{thm:series} converges.
\end{proof}
\subsection{Frobenius defects}
\begin{proposition}\label{prop:defect}
Let $R$ be an $F$-finite local domain, let $I$ be an ideal and put $H_q=\HH_\m(R/I^{[q]})$. There is $0\ne c\in R$ such that, writing $t_q(c)=\len_R(0:_{H_q}c)$,
\[
 -\frac{t_q(c)}{q^d}\le a_{e+1}(R,I)-a_e(R,I)
 \le \frac{p\,t_{pq}(c)}{(pq)^d},\qquad q=p^e .
\]
In particular, the following statements hold.
\begin{enumerate}
\item If $\sum_e p^{-ed}t_{p^e}(c)<\infty$, the sequence converges to a finite limit.
\item If $t_q(c)=O(q^{d-\eta})$ for some $\eta>0$, it converges with error $O(q^{-\eta})$.
\item If $a_e$ is bounded and the negative parts of its successive differences are summable, it converges.
\end{enumerate}
\end{proposition}
\begin{proof}
We first establish the two inequalities. Choose injections $R^r\to F_*R$ and $F_*R\to R^r$ with both composites multiplication by $c$. They are obtained from an isomorphism over the fraction field by clearing denominators. Modulo $I^{[q]}$ and on vertex torsion these give maps $H_q^r\rightleftarrows F_*H_{pq}$ with the same composites. The first kernel has length at most $r\,t_q(c)$, and its cokernel is a quotient of $(F_*H_{pq})/c(F_*H_{pq})$. Its length is at most $p^\alpha\len_R(0:_{H_{pq}}c^p)\le p^{\alpha+1}t_{pq}(c)$. The last inequality follows from the injections $(0:_{H_{pq}}c^i)/(0:_{H_{pq}}c^{i-1})\hookrightarrow (0:_{H_{pq}}c)$ induced by multiplication by $c^{i-1}$ for $1\le i\le p$. Dividing the difference of the cokernel and kernel lengths by $p^\alpha(pq)^d$ gives the desired inequalities.

\proofpart{i} The two inequalities give
\[
 |a_{e+1}-a_e|\le q^{-d}t_q(c)+p(pq)^{-d}t_{pq}(c).
\]
Thus the successive differences are absolutely summable.
\proofpart{ii} By (i), the limit $a$ is finite, and summing the bounds $|a_{j+1}-a_j|=O(p^{-j\eta})$ for $j\ge e$ gives $|a-a_e|=O(q^{-\eta})$.
\proofpart{iii} Set $\eps_e=\max\{0,a_e-a_{e+1}\}$. By hypothesis, $\sum_e\eps_e<\infty$. The sequence $a_e-\sum_{j\ge e}\eps_j$ is nondecreasing and bounded above, so it converges. Since the tail of the series tends to zero, $(a_e)$ converges as well.
\end{proof}

There is also a signed comparison that uses only saturation. Put $J_q=I^{[q]}:\m^\infty$, $L_q=\ell_R(J_q/I^{[q]})$ and
\[
D_q=\ell_R(J_q^{[p]}/I^{[pq]})-p^dL_q,\qquad B_q=\ell_R(J_{pq}/J_q^{[p]}).
\]
Taking $p$th powers of a saturation relation gives $I^{[pq]}\subseteq J_q^{[p]}\subseteq J_{pq}$. Both quotients have finite length and $B_q\ge0$. Additivity of length gives
\begin{equation}\label{eq:sat-increment}(pq)^d(a_{e+1}-a_e)=D_q+B_q.\end{equation}
Consequently, if $a_e$ is bounded and $\sum_e p^{-ed}\max\{0,-D_{p^e}\}<\infty$, Proposition~\ref{prop:defect} gives finite convergence.
\subsection{Linear truncations}
Suppose that $(R,\m)$ is an analytically unramified local domain. Write $I_q=I^{[q]}$, $J_q=I_q:\m^\infty$ and $H_q=J_q/I_q$. For an integer $C>0$ put $T_q(C)=H_q\cap\m^{Cq}(R/I_q)$. In a finitely generated positively graded domain over a field, localized at its vertex, with $I$ homogeneous, we may instead take $T_q(C)$ to be the sum of the graded pieces of $H_q$ of degree at least $Cq$ before localization.

In the graded setting, bounds on the degrees of generators of local cohomology modules in terms of approximate resolutions were obtained by Kustin, Polini, and Ulrich \cite{KPU20}. Here we instead study normalized lengths after a linear truncation, without assuming a uniform linear bound on the highest nonzero degree of $H_q$.

\begin{proposition}\label{prop:tails}
With the above notation, the following statements hold.
\begin{enumerate}
\item For either truncation the limits $\beta_C=\lim_{e\to\infty}q^{-d}\len_R(H_q/T_q(C))$ exist.
\item If $\limsup_e a_e(R,I)<\infty$, define
\[
 \beta=\lim_{C\to\infty}\beta_C,\qquad
 \delta_+=\lim_{C\to\infty}\limsup_e q^{-d}\len_R T_q(C),\qquad
 \delta_-=\lim_{C\to\infty}\liminf_e q^{-d}\len_R T_q(C).
\]
Then $\limsup_e a_e=\beta+\delta_+$ and $\liminf_e a_e=\beta+\delta_-$. In particular, convergence holds if and only if $\delta_+=\delta_-$, and $\delta_+=0$ implies finite convergence.
\end{enumerate}
\end{proposition}
\begin{proof}
\proofpart{i} The families $I_q$ and $J_q$ satisfy the defining inclusions $I_q^{[p]}\subseteq I_{pq}$ and $J_q^{[p]}\subseteq J_{pq}$ of $p$-families. For the saturation inclusion, raise a relation $\m^N x\subset I_q$ to Frobenius powers and use that $(\m^N)^{[p]}$ is $\m$-primary. Put $V_q=\m^{Cq}$ for the local truncation or take $V_q$ to be the ideal of elements of degree $\ge Cq$ in the graded case, localized at the vertex. Both are $p$-families. The two families $I_q+V_q$ and $J_q+V_q$ contain a linear power of $\m$. Analytic unramifiedness gives the nilradical hypothesis in the volume theorem for $p$-families, so their normalized colengths have finite limits by \cite[Theorem 5.15]{HJ}. If a family is the unit ideal at any level, it remains so thereafter and its limit is zero. Subtracting the two colengths gives $\len_R(H_q/T_q(C))$. This also identifies the graded truncation since $I_q$ and $J_q$ are homogeneous and localization preserves the finite-length quotient.

\proofpart{ii} The numbers $\beta_C$ increase and are bounded by $\liminf_e a_e$. The upper and lower normalized tail limits decrease with $C$. For fixed $C$, (i) and additivity of length give
\[
 \limsup_e a_e=\beta_C+\limsup_e q^{-d}\len_R T_q(C),
\]
and similarly for the lower limit. Letting $C\to\infty$ proves the assertions.
\end{proof}

\paragraph{One-dimensional quotients.} Suppose $\dim R/I=1$ and (LC) holds with exponent $Bq$. Choose $x\in\m^B$ that is a parameter modulo $I$. Let $M_q=R/I^{[q]}$ and $H_q=H^0_\m(M_q)$. The associated primes of $M_q/H_q$ are minimal over $I$, so $x$ is regular on $M_q/H_q$. Since $x^qH_q=0$, if $x^{iq}v\in H_q$, regularity gives $v\in H_q$ and hence $x^{iq}v=0$ for $i=1,2$. Thus the sequences
\[
0\longrightarrow H_q\longrightarrow M_q/x^{iq}M_q\longrightarrow (M_q/H_q)/x^{iq}(M_q/H_q)\longrightarrow0
\]
are exact. Regularity implies that the length of the last term for $i=2$ is twice its length for $i=1$. Consequently
\[
\ell_R(H_q)=2\ell_R(R/(I^{[q]},x^q))-\ell_R(R/(I^{[q]},x^{2q})).
\]
Monsky's theorem gives finite convergence. This applies to homogeneous ideals with one-dimensional quotient at the vertex by \cite[Theorem 1]{V00} and \cite[Theorem 2.2]{dimone}. See also \cite[Corollary 6.7]{HJ} and \cite[Proposition 2.4]{vraciu}.

\paragraph{Finite $F$-representation type.} We use finite $F$-representation type in the sense of \cite[Definition 1.1]{Yao}. See \cite[Section 5.1 and Theorem 5.2]{coeff} for applications to uniform postulation and normalized Hilbert coefficients. If an $F$-finite local domain satisfies $F_*^e R\cong\bigoplus_i M_i^{\oplus a_{e,i}}$ for a fixed list of nonzero modules occurring as summands of some $F_*^eR$, their positive ranks give $\sum_i a_{e,i}\le r^e$, hence $a_e(M)\le\max_i\lambda_M(M_i)$. For $s(R)>0$, finite convergence follows from Theorem~\ref{thm:intropositive}. Under Krull--Schmidt the limits $v_i=\lim_e a_{e,i}/r^e$ exist and are rational for distinct indecomposable summands by \cite[Theorem 3.11]{Yao}. Then $e_{\rm gHK}(M)=\sum_i v_i\lambda_M(M_i)\in\mathbb Q$ without requiring $s(R)>0$ (see \cite{svdb}). The logarithmic example therefore has infinite $F$-representation type. For a different construction using nonrational Hilbert--Kunz series, see \cite[Corollary 7.2]{nodal}.

\section{Distribution of Kronecker minimal indices}\label{sec:pencil}
Throughout Sections 3--6 let $k=\F_2$, $h=(x^2+yz)(y^2+xz)$, $E_q=k[x,y,z]/(x^q,y^q,z^q)$ and
\[A=k[x,y,z,u,w]/(uz^4+wh).\]
Give $A$ the bigrading $(1,0)$ on $x,y,z$ and $(0,1)$ on $u,w$. The incidence surface is the blowup of $V(z^4,h)$ in $\mathbb P^2$, since these relatively prime generators form a regular sequence with the displayed Rees equation. The two base components are curvilinear of length eight. On $x=1$, put $v=z+y^2$ to obtain $(z^4,h)=(v,y^8)$ locally, and interchange $x,y$ at the other point. Each exceptional fibre is a projective line. On $u=1$, the substitution $W=w(1+yz)+v^3$ gives $vW=y^8$, while the complementary chart $v=y^8s$ is smooth. Thus there are two $A_7$ singularities. The rational map is resolved by eight successive point blowups above each base point, as the continuing chart replaces $(v,y^j)$ by $(v/y,y^{j-1})$ and the other gives the unit ideal. The fibres at $[1:0]$ and $[0:1]$ are the quadruple line and the union of two conics.

For each $a$ consider the pencil $\Phi_{q,a}=u\mu_{z^4}+w\mu_h$ from $(E_q)_{a-4}$ to $(E_q)_a$, where $\mu$ denotes multiplication. Let $M_a(c)$ be the number of right Kronecker blocks of index $c$ in its canonical form \cite[Chapter XII, Sections 4--5]{Gant}. A block of index $c$ has $c+1$ source columns and $c$ target rows. Its homogeneous polynomial kernel is generated by a vector of degree $c$ in $u,w$. In particular, the kernel sheaf of
\[(E_q)_{a-4}\otimes\mathcal O_{\mathbb P^1}(-1)\longrightarrow(E_q)_a\otimes\mathcal O_{\mathbb P^1}\]
is the direct sum of $\mathcal O_{\mathbb P^1}(-c-1)$ with multiplicity $M_a(c)$. Thus the largest right index determines the most negative summand of the kernel bundle.

We recall the results of Trung and Truong that will be used below. By \cite[Proposition 2.2]{TT}, multiplication by $h$ is surjective in target degree $a_0=3q/2+1$ for $q\ge4$. In this degree the character-one pencil for weights $(1,2,0)$ modulo three has a one-dimensional generic kernel whose right index is $2^{e+\lfloor e/2\rfloor-3}-1$ for $q=2^e\ge8$ by \cite[Theorem 8.2]{TT}. By \cite[Proposition 3.2]{TT}, the escape polynomial $P_j$ at level $j\ge1$ has $8^{j-1}$ distinct nonzero roots, and the sets of roots at different levels are disjoint. For such a root $\xi$, put $q_0=2\cdot4^j$ and $f=h+\xi z^4$. The smooth quartic $C=V(f)$ has a one-dimensional critical annihilator in $E_{q_0}$ generated by $F_0$ of degree $3q_0/2-5$. Moreover,
\[\operatorname{Syz}_C(x^{q_0},y^{q_0},z^{q_0})(3q_0/2)\cong\mathcal O_C(1)\oplus\mathcal O_C(-1)\]
by \cite[Theorem 3.4]{TT}. The corresponding nonzero section of the twist by $3q_0/2-1$ is nowhere zero, since this twist is $\mathcal O_C\oplus\mathcal O_C(-2)$. By \cite[Proposition 5.2]{TT}, there is a first lift $F_1$ of the same degree satisfying $fF_1=z^4F_0$ in $E_{q_0}$. After Frobenius pullback of order $m=q/q_0$, the total relation degree of the resulting section is $3q/2-m$. We may extend $k$ to its algebraic closure when computing the indices because the dimensions of the homogeneous polynomial kernels are unchanged under field extension.

Let $Q_a$ be the cokernel sheaf of the pencil with source twisted by $\mathcal O_{\mathbb P^1}(-1)$. For $a\ge a_0$ it is a torsion sheaf, since the surjectivity of multiplication by $h$ propagates in degree.
\subsection{Local elementary divisors}
The following lemma extends the lifting argument in \cite[Proposition 5.7]{TT} to all characters and varying target degrees.
\begin{lemma}\label{lem:exceptional-length}
At an exceptional parameter of level $j$ put $m=q/(2\cdot4^j)\ge1$. For $a=3q/2+r$ with $r\ge1$, the following statements hold.
\begin{enumerate}
\item The local length of $Q_a$ is at least
\[2m\dim_{\bar k}(\bar k[x,y,z]/(f))_{m+1-r},\]
where negative graded pieces are zero. In particular, at $a_0$ this length is at least $2m(4m-2)$ if $m\ge4$.
\item If $m<r-1$, the stalk of $Q_a$ vanishes.
\end{enumerate}
\end{lemma}
\begin{proof}
\proofpart{i} Put $D=3q-3$. The perfect pairing $(E_q)_i\times(E_q)_{D-i}\to k$ identifies the transpose of multiplication by $f$ in target degree $a$ with multiplication by $f$ from degree $D-a=3q/2-3-r$ to degree $D-a+4=3q/2+1-r$. For polynomial representatives write $fF_0=\sum_{i=1}^3 x_i^{q_0} A_i$, where $(x_1,x_2,x_3)=(x,y,z)$. Raising this identity to the $m$th power gives
\[f(f^{m-1}F_0^m)=\sum_{i=1}^3 x_i^q A_i^m.\]
The element $f^{m-1}F_0^m$ has degree $3q/2-m-4$. Its syzygy on $C$ is the Frobenius pullback of the nowhere-zero critical section. Multiplication by that section embeds $\mathcal O_C(m+1-r)$ into the syzygy bundle twisted by $3q/2+1-r$. Since restriction of homogeneous forms to $C$ is surjective on global sections, the multiples of the section by a basis of $(\bar k[x,y,z]/(f))_{m+1-r}$ are independent. The annihilator--syzygy correspondence in \cite[Lemma 3.1]{TT} applies in total relation degree $3q/2+1-r<2q$, below all polynomial Koszul boundaries. These independent directions belong to the full pencil, including all three characters.

Put $f_t=f+tz^4$. The identity defining $F_1$ gives $f_t(F_0+tF_1)\equiv0\pmod{t^2}$ in $E_{q_0}[[t]]$. Raising to the $m$th power shows that
\[f_t\big(f_t^{m-1}(F_0+tF_1)^m\big)\equiv0\pmod{t^{2m}}\quad\text{in }E_q[[t]].\]
Multiplying the vector in parentheses by representatives of the same homogeneous basis gives lifts of all the independent directions above. In the Smith form of the generically injective transpose over $\bar k[[t]]$, any coordinate belonging to an elementary divisor $t^\lambda$ with $\lambda<2m$ must vanish modulo $t$ for a vector whose image is divisible by $t^{2m}$. The independent reductions of these lifts therefore force at least $\dim_{\bar k}(\bar k[x,y,z]/(f))_{m+1-r}$ elementary divisors of exponent at least $2m$. Transposition preserves the nonzero elementary divisors, and their exponents sum to the local length of $Q_a$. At $r=1$ the quartic Hilbert function is $4m-2$ for $m\ge4$.

\proofpart{ii} The kernel of the transpose on the fibre is $H^0(C,\mathcal E_q(1-r))$, where
\[\mathcal E_q=\operatorname{Syz}_C(x^q,y^q,z^q)(3q/2)\cong\mathcal O_C(m)\oplus\mathcal O_C(-m)\]
by Frobenius pullback. If $m<r-1$, both summands have negative twist. The kernel is zero, and Nakayama's lemma gives the vanishing of the stalk of $Q_a$.
\end{proof}
\subsection{Upper bounds}

\begin{proposition}\label{prop:spectral}
The following statements hold with absolute comparison constants.
\begin{enumerate}
\item For $t\ge1$, $\displaystyle\sum_a\sum_{c\ge tq}M_a(c)\ll q^2t^{-4}$.
\item The largest right index is $O(q^{3/2})$ and is $\gg q^{3/2}$ for all sufficiently large dyadic $q$.
\item For $a=3q/2+r$ with $1\le r\le q/2$, the largest index is $O(q^{3/2}/\sqrt r)$.
\end{enumerate}
\end{proposition}
\begin{proof}
Write $H(a)=\dim_k(E_q)_a$. Surjectivity propagates from $a_0$ since $E_q/(h)$ is standard graded, and duality for the socle in degree $3q-3$ gives generic injectivity below $a_0$. Thus all right blocks occur at $a\ge a_0$. The total number is $\sum_{a\ge a_0}(H(a-4)-H(a))=\sum_{a=a_0-4}^{a_0-1}H(a)=O(q^2)$. This difference is $8r-4$ when $a=3q/2+r$ lies in the interior range $q+4\le a<2q$, by the truncated polynomial Hilbert function.

We first establish a bound at the central offsets and then use a Frobenius recurrence to estimate the remaining indices. Let $Q_a$ be the sheaf cokernel of the pencil on $\mathbb P^1$, with source twisted by $\cO(-1)$. For $a\ge a_0$, it is a torsion sheaf. Each right block uses $c$ target rows and is surjective as a sheaf map. The regular blocks use as many rows as the degree of their determinant. Hence
\[
 \sum_c cM_a(c)=H(a)-\len Q_a.
\]
For fixed $r\ge1$, at $a=3q/2+r$ the contribution at infinity is at least $q^2/2-O_r(q)$. Indeed, impose $x^q=y^q=0$ and $z^4+sh=0$ over $\bar k[[s]]$. The latter is monic in $z$, so in degree $a$ the module before imposing $z^q=0$ is free of rank $2q+2-4r$ for large $q$. The remaining relation $z^q=s^{q/4}h^{q/4}$ vanishes modulo $s^{q/4}$, giving the claim.

At the exceptional finite parameters of level $j$, Lemma~\ref{lem:exceptional-length} gives length at least $2m(4m-O_r(1))$, where $m=q/(2\cdot4^j)$. Put $J=\max\{j:2\cdot4^j\le q\}$. Since the parameters are distinct, the sum of these lengths is at least
\[\sum_{j=1}^J8^{j-1}(8m^2-O_r(m))=q^2/4-O_r(q^{3/2}).\]
Indeed, $8^{j-1}8m^2=(q^2/4)2^{-j}$, $2^J\asymp\sqrt q$, and $\sum_{j=1}^J8^{j-1}m=O(q^{3/2})$. Together the contributions give $\sum_c cM_a(c)=O_r(q^{3/2})$ because $H(a)=3q^2/4+O_r(q)$. We use this bound only for $1\le r\le4$.

Let $s_q(a)$ be the largest right index in degree $a$, with value zero when there are none. If $r\ge5$, the generic map from degree $a-8$ to $a-4$ is onto. The kernel of the squared pencil in degree $a-8$ therefore maps onto the generic kernel of the original pencil in degree $a-4$. Indeed, over $k(u,w)$, if $\Phi v=0$ choose $w_0$ with $\Phi w_0=v$. Then $\Phi^2w_0=0$. The parity decomposition of $E_q$ is
\[E_q=\bigoplus_{\epsilon\in\{0,1\}^3}x^{\epsilon_1}y^{\epsilon_2}z^{\epsilon_3}k[x^2,y^2,z^2]/(x^q,y^q,z^q),\]
where each summand denotes its image in $E_q$. Multiplication by $\Phi^2=u^2z^8+w^2h^2$ preserves this decomposition. A parity vector of weight $i$ gives the pencil at $q/2$ and target degree $(a-i)/2$, after the flat substitution $(u,w)\mapsto(u^2,w^2)$. Flatness of this substitution implies that kernel generators have twice their original degrees. Multiplication by $\Phi$ gives a generic spanning set in degree at most $2\max_i s_{q/2}((a-i)/2)+1$. In a homogeneous kernel basis, generators of greater degree cannot occur in the span over the fraction field of these vectors. Consequently
\[
 s_q(a)+1\le 2\max_{0\le i\le3,\ i\equiv a\ (2)}
                  (s_{q/2}((a-i)/2)+1).
\]
The central estimate and induction give the uniform bound $O(q^{3/2})$, including a fixed finite set of initial levels. For $8\le r\le q$, iterate to the largest dyadic $2^k\le r/8$. At step $h$ the offsets are at least $r/2^h-3(1-2^{-h})$. Thus every step used is valid. The terminal bound gives $s_q(a)+1\ll q^{3/2}/\sqrt r$. The same estimate holds for the bounded positive offsets.

For $a>2q+1$ all target monomials are divisible by $z^4$. Let $S$ be the right inverse to $\mu_{z^4}$ obtained by dividing these monomials by $z^4$. Then $(S\mu_h)^q=0$ because $h$ raises the total $x,y$ degree by at least two. Over $u=1$ we have $\mu_{z^4}(1+wS\mu_h)=\mu_{z^4}+w\mu_h$. Since $(S\mu_h)^q=0$, the inverse is a polynomial of degree at most $q-1$ in $w$. Thus the vectors $(1+wS\mu_h)^{-1}v$, for a basis $v$ of $\ker\mu_{z^4}$, span the kernel. Homogenizing yields $s_q(a)\le q-1$. For $a>3q+1$ the pencil has no source or target, so there are no further indices to consider.

\proofpart{i} For sufficiently large $t$, the preceding bounds imply that indices at least $tq$ can occur only for $1\le r\ll q/t^2$, in the interior range $q+4\le a<2q$. Summing the number $8r-4$ of indices in this range gives $O(q^2t^{-4})$. For bounded $t\ge1$, the bound follows from the total count $O(q^2)$.

\proofpart{ii} The lower bound follows from the central index $2^{e+\lfloor e/2\rfloor-3}-1$ of \cite[Theorem 8.2]{TT}. The upper bound was proved above.
\proofpart{iii} This follows from the offset estimate above.
\end{proof}

\subsection{Lower bounds and moments}

\begin{proposition}\label{prop:sum}
Write $S_q(a)=\sum_c cM_a(c)$ and $a_0=3q/2+1$. For all sufficiently large dyadic $q$ and integers $16\le r\le q/1024$,
\[
 S_q(3q/2+r)\ge q^{3/2}\sqrt r/64 .
\]
\end{proposition}
\begin{proof}
Put $a=3q/2+r$. First, multiplication by $x$ gives a surjection $Q_{a-1}\to Q_a$ for $a\ge q+3$ at every point of the parameter line. The cokernel on a fibre is the degree-$a$ part of
\[
 k[y,z]/(y^q,z^q,u z^4+w y^3z)
\]
at that parameter $[u:w]$. The binary quartic is always nonzero. Take a linear form $l$ coprime to it. Then $l^q\in(y^q,z^q)$. The complete intersection of $l^q$ and the quartic has top degree $q+2$. Fibrewise vanishing gives the asserted surjectivity by Nakayama. Consequently every local length is nonincreasing from $a_0$ onward, since generic surjectivity makes all these sheaf cokernels torsion.

Fix an integer $16\le r\le q/1024$, put $a=3q/2+r$, and select the largest $m=q/(2\cdot4^j)$, $j\ge1$, strictly below $r-1$. The admissible values descend in factors of four down to one or two. Thus $(r-1)/4\le m<r-1$. At each of the $8^{j-1}$ exceptional parameters the local length drops by at least $2m^2$ by Lemma~\ref{lem:exceptional-length}. The other local lengths do not increase. It follows that
\[
 \ell(Q_{a_0})-\ell(Q_a)
 \ge 2m^2 8^{j-1}
 =\frac{q^{3/2}\sqrt m}{8\sqrt2}
 \ge \frac{q^{3/2}\sqrt r}{32}.
\]
The comparison uses the full sheaf, regardless of the characters.

The row-count identity gives $S_q(a)=\dim (E_q)_a-\ell(Q_a)$. The exact row loss is $\dim (E_q)_{a_0}-\dim (E_q)_a=r^2+3r-4$ by the truncated-cubic Hilbert function. On our interval it is bounded by $2r^2\le q^{3/2}\sqrt r/64$. As $S_q(a_0)\ge0$, subtraction yields
\[
 S_q(a)\ge q^{3/2}\sqrt r/64 .
\]
\end{proof}

We next count the large indices in each range of offsets.

\begin{proposition}\label{prop:intermediate}
Write $a=3q/2+r$. Then the following statements hold.
\begin{enumerate}
\item Uniformly for $16\le r\le q/1024$, there are $\asymp r$ right indices of order $q^{3/2}/\sqrt r$, with absolute comparison constants.
\item For each fixed real $j>0$ and each dyadic $R$ with $16\le R$ and $2R\le q/1024$,
\[
 \sum_{R\le r<2R}\sum_c c^jM_{3q/2+r}(c)
       \asymp_j q^{3j/2} R^{2-j/2}.
\]
\end{enumerate}
\end{proposition}
\begin{proof}
\proofpart{i} Put $L=q^{3/2}/\sqrt r$. There are $8r-4$ indices, all at most $CL$ by the halving estimate in Proposition~\ref{prop:spectral}. The lower bound in Proposition~\ref{prop:sum} gives a sum of at least $\kappa rL$ for an absolute $\kappa>0$. Indices smaller than $\kappa L/16$ contribute at most $\kappa rL/2$. At least $\kappa r/(2C)$ indices remain, proving (i).

\proofpart{ii} By (i) and Proposition~\ref{prop:spectral}(iii), the moment in each offset is $\asymp_j r(q^{3/2}/\sqrt r)^j$. Sum over $R\le r<2R$.
\end{proof}

\begin{theorem}\label{cor:moments}
The following statements hold.
\begin{enumerate}
\item There are absolute constants $A_1,B_1,\eta>0$ such that for all sufficiently large dyadic $q$ and $1\le t\le\eta\sqrt q$,
\[ A_1q^2t^{-4}\le\sum_a\sum_{c\ge tq}M_a(c)\le B_1q^2t^{-4}.\]
\item For every real $j>0$, putting $N_j(q)=\sum_{a,c}c^jM_a(c)$, we have
\[N_j(q)\asymp_j\begin{cases}q^{j+2},&0<j<4,\\q^6\log q,&j=4,\\q^{3j/2},&j>4.\end{cases}\]
\end{enumerate}
\end{theorem}
\begin{proof}
\proofpart{i} The upper tail bound is Proposition~\ref{prop:spectral}. By Proposition~\ref{prop:intermediate}, at least $\gamma r$ indices are at least $\kappa_0q^{3/2}/\sqrt r$ for $16\le r\le q/1024$, where $\gamma,\kappa_0>0$ are absolute. Choose $0<\epsilon\le\min(1/2048,\kappa_0^2/2)$ and $\eta=\epsilon/32$. Set $R=\lfloor\epsilon q/t^2\rfloor$. Then $R\ge32$, $2R\le q/1024$, and $R\ge\epsilon q/(2t^2)$. Each offset $R\le r<2R$ contributes at least $\gamma r$ indices at least $tq$. Summing gives the lower tail estimate.

\proofpart{ii} The layer formula
\[N_j(q)=j\int_0^\infty v^{j-1}\sum_{a,c\ge v}M_a(c)\,dv\]
together with the total count $O(q^2)$ and maximal index bound yields the upper estimate
\[O_j\left(q^{j+2}\left(1+\int_1^{C\sqrt q}t^{j-5}\,dt\right)\right).\]
The lower tail estimate gives the corresponding lower bound for $j\ge4$ by integration up to $\eta\sqrt q$. For $j<4$, the count at $t=1$ already gives the required lower bound.
\end{proof}

For comparison, all exponents in $[0,1]$ occur as orders of individual splitting indices on the incidence pencil $ux+wy$ in $k[x,y,u,w]/(ux+wy)$ for $I=(x,y)$. Given $1\le c\le q-1$, take target degree $2q-1-c$ in $k[x,y]/(x^q,y^q)$. In the ordered monomial bases the pencil has $c$ rows and $c+1$ columns with the two adjacent diagonals $u,w$. It is a single right block of index $c$. Taking $c=\min(q-1,\lfloor q^\alpha\rfloor)$ realizes every $0\le\alpha\le1$ for $q\ge2$. On the quartic, choosing $r$ fixed or proportional to $q$ in Proposition~\ref{prop:intermediate} also realizes the endpoints $3/2$ and $1$. These are statements about selected coefficient degrees. The global maximal indices of the two pencils have orders $q$ and $q^{3/2}$ respectively.

\subsection{Finite convergence on the quartic hypersurface}
\begin{theorem}\label{thm:original}
Let $k$ be a perfect field of characteristic $p$, let $B=k[x_1,\dots,x_n]$ with $n\ge2$, and let $z$ be one of its variables. Let $h\in B$ be homogeneous of degree $r\ge1$ and not divisible by $z$. Set
\[
 R=B[u,w]/(uz^r+wh),\qquad I=(x_1,\dots,x_n)R,
 \qquad N=\lceil r(p-1)/p\rceil .
\]
Give all variables degree one and localize at the vertex. Let $C_q$ be the largest right minimal index of the pencils $uz^r+wh$ acting between the graded pieces of $B/(x_1^q,\ldots,x_n^q)$, with value zero if there are no positive right indices. Then the following statements hold.
\begin{enumerate}
\item If
\[
 \sum_{e\ge0}\frac{C_{p^e}}{p^{2e}}<\infty,
\]
then $a_e(R,I)$ has a finite limit.
\item If $C_q=O(q^{2-\eps})$ for some $\eps>0$, the error is $O(q^{-\eps})$. In particular, for the quartic of Section~\ref{sec:pencil}, $q^{-4}\len_R\HH_\m(R/I^{[q]})$ converges with error $O(q^{-1/2})$.
\end{enumerate}
\end{theorem}
\begin{proof}
The relation is primitive and linear in $u$, so $R$ is a domain of dimension $n+1$. Over $R_z$ the monomials in $x_1,\dots,x_n,w$ with all exponents less than $p$ form a Frobenius basis, since $R_z=B_z[w]$. They therefore define an injection of $R^{p^{n+1}}$ into $F_*R$. Its cokernel is killed by $z^N$. To see this, the full pushforward is generated by monomials also allowing exponents $0\le a<p$ of $u$, and
\[
 z^{pN}u^a=z^{pN-ra}(-wh)^a\in B[w].
\]
Comparison in Proposition~\ref{prop:defect} can thus use $c=z^N$. Multiplication by $z^N$ followed by the inverse of the injection gives the reverse map. Both composites multiply by $z^N$.

Compute the torsion in the graded ring before localization, which preserves the length of vertex torsion.
Give $u,w$ parameter degree one and the $x_i$ parameter degree zero. The coefficient variables act nilpotently on $R/I^{[q]}$. The Kronecker presentation in each coefficient degree identifies $H_q$ with the direct sum of finite cokernels of the right blocks. Indeed, the regular and left blocks have injective presentations over $S_0=k[u,w]$, so their cokernels have depth at least one at the vertex by the depth lemma. For a right block of index $c\ge1$ the resolution is
\[0\longrightarrow S_0(-c-1)\longrightarrow S_0(-1)^{c+1}\longrightarrow S_0^c\longrightarrow W_c\longrightarrow0.\]
Its maximal minors generate $(u,w)^c$, and its Hilbert function is $c-s$ for $0\le s<c$ and zero otherwise. Each such cokernel is generated in parameter degree zero, vanishes in parameter degrees $\ge C_q$, and multiplication by $u$ maps each parameter piece onto the next. Indeed for a block of index $c$ one can use generators $e_0,\ldots,e_{c-1}$ with relations $ue_0=we_{c-1}=0$ and $we_{i-1}+ue_i=0$ for $1\le i<c$. These surjections descend to $H_q/z^NH_q$. Its degree-zero piece has dimension at most $\min(N,q)q^{n-1}$, by rank-nullity on $(H_q)_0$ and the inclusion
\[
 (0:_{(H_q)_0}z^N)\subseteq
 (0:_{B/(x_1^q,\ldots,x_n^q)}z^N).
\]
Thus, by the kernel--cokernel length equality for multiplication by $z^N$ on the finite-length module $H_q$,
\[
 t_q(z^N)=\len_R(H_q/z^NH_q)\le\min(N,q)q^{n-1}C_q.
\]
\proofpart{i} Apply Proposition~\ref{prop:defect}(i), using $q^{-\dim R}t_q(z^N)\le NC_q/q^2$.
\proofpart{ii} Apply Proposition~\ref{prop:defect}(ii) with $t_q(z^N)=O(q^{n+1-\eps})$. For the quartic, Proposition~\ref{prop:spectral}(ii) gives $C_q=O(q^{3/2})$, so $\eps=1/2$.
\end{proof}

\section{Diagonal constructions and asymptotic growth}\label{sec:products}
For integers $b\ge1$ and $\kappa\ge1$, let $B=k[t_1,\ldots,t_b]$ with its standard grading and give $x,y,z$ weight one and $u,w$ weight $\kappa$ in $A$. Put
\[
C_{b,\kappa}=\bigoplus_{n\ge0} A_n\otimes_k B_n,\qquad
L_{b,\kappa}=(x\otimes t_i,y\otimes t_i,z\otimes t_i:1\le i\le b).
\]
Write $C_b=C_{b,b+1}$ and $P_b=L_{b,b+1}$. For a homogeneous ideal $W$ of a positively graded algebra $C$ with $C_0=k$, put $h_W(q)=\dim_k H^0_{C_+}(C/W^{[q]})$. Put $G_q^{(b,\kappa)}=q^{-(b+3)}h_{L_{b,\kappa}}(q)$ and use auxiliary weights for cutoffs. Taking the $(b+1)$st Veronese on both sides identifies $\operatorname{Proj}C_b$ with $\operatorname{Proj}A\times\mathbb P^{b-1}$, where $A$ has the indicated weights, with polarization $\mathcal O(b+1)\boxtimes\mathcal O(b+1)$. The prime $P_b$ cuts out $\mathbb P^1\times\mathbb P^{b-1}$.
\subsection{Diagonal rings and the length formula}
\begin{lemma}\label{lem:diagonal}
Let $b\ge3$ and $\kappa\ge2$. Then the following statements hold.
\begin{enumerate}
\item The ring $C_{b,\kappa}$ is a geometrically normal and geometrically integral Cohen--Macaulay domain of dimension $b+3$, standard graded in total $A$-degree. The ideal $L_{b,\kappa}$ is a height-two prime. When $\kappa=b+1$, the ring is Gorenstein with canonical shift $-b$ in auxiliary weight and zero in standard degree.
\item For $b\ge4$,
\[h_{L_{b,\kappa}}(q)\asymp_{b,\kappa}q^{3(b+1)/2}.\]
\item The length is given by \eqref{eq:block}, where the finite-length correction is supported in weights $n\le b(q-1)$ and has size $O(q^{b+3})$.
\end{enumerate}
These assertions persist under algebraic extension of the ground field.
\end{lemma}
\begin{proof}
\proofpart{i} The hypersurface $A$ is geometrically integral and geometrically normal by \cite[Proposition 2.1]{TT}, and is Cohen--Macaulay. Pairing each of its five generators with all monomials of matching weight in $B$ generates the diagonal by monomial factorization, with each paired generator of standard degree one.

The diagonal is the degree-zero subring of the normal ring $A\otimes_k B$ for the difference grading. An element of its fraction field integral over it lies in $A\otimes_k B$, and clearing a degree-zero denominator shows it has no components of nonzero difference degree. Adjoining $t_b$ to the diagonal fraction field gives the fraction field of $A\otimes_k B$, using the paired generators and the ratios $(x\otimes t_i)/(x\otimes t_b)$. The difference grading shows $t_b$ is transcendental over the diagonal fraction field. Hence the dimension is $b+3$.

For $J=(x,y,z)A$, monomial factorization gives $(L_{b,\kappa})_n=J_n\otimes_k B_n$. The quotient is the diagonal of $k[u,w]\otimes_k B$, a domain of dimension $b+1$ by the same fraction-field argument using pairs with monomials in $B_\kappa$. Thus $L_{b,\kappa}$ is prime of height two.

Put $S=A\otimes_k B$ and let $\Delta$ denote the diagonal functor. The radical of $(C_{b,\kappa})_+S$ equals $A_+S\cap B_+S$, since a prime containing the paired generators either contains all $t_i$ or all generators of $A_+$. The top local cohomology of $A$ has highest weight $1-\kappa$ and that of $B$ has highest degree $-b$. As both factors are Cohen--Macaulay, the local cohomology of $S$ supported at either extended irrelevant ideal has zero diagonal. Localization at diagonal generators commutes with taking difference degree zero, so the graded \v{C}ech complex and Mayer--Vietoris give
\[H^i_{(C_{b,\kappa})_+}(C_{b,\kappa})\cong (H^{i+1}_{A_+S+B_+S}(S))_\Delta.\]
This vanishes unless $i=b+3$. Graded duality, which commutes with taking diagonals degree by degree, yields the canonical module $(\omega_S)_\Delta$. In the gradings of $x,y,z$, $u,w$ and $t_i$, the hypersurface formula gives $\omega_S=S(1,-1,-b)$. For $\kappa=b+1$ the weighted shifts agree, giving $(\omega_S)_\Delta=C_b(-b)$ with standard shift $1-1=0$.

For use in the proofs of (ii) and (iii), we first compute the torsion length. There is a surjection from $C_{b,\kappa}/L_{b,\kappa}^{[q]}$ onto the diagonal of $(A/J^{[q]})\otimes_k B$. Indeed, independent multiplication in the two factors gives
\[(L_{b,\kappa}^{[q]})_n=(J^{[q]})_n\otimes_k ((t_1^q,\ldots,t_b^q)B)_n.\]
The kernel of the surjection in weight $n$ is $(J^{[q]})_n\otimes_k (B/(t_1^q,\ldots,t_b^q))_n$. It vanishes for $n>b(q-1)$. The weighted Hilbert series $(1-t^{4+\kappa})/((1-t)^3(1-t^\kappa)^2)$ has a pole of order four at one and all other poles have order at most two. Hence $\dim_k(C_{b,\kappa})_n=O_{b,\kappa}((n+1)^{b+2})$, and the dimension $E'_q$ of the kernel is $O(q^{b+3})$. The kernel has finite length, so taking vertex torsion gives a short exact sequence by the vanishing of its first local cohomology.

For a finite graded $A$-module $N$, vertex torsion in $(N\otimes_k B)_\Delta$ equals $(H^0_{A_+}(N)\otimes_k B)_\Delta$. One inclusion follows from the first factors of the diagonal generators. Conversely write a homogeneous torsion element as $\sum_j n_j\otimes b_j$ with the $b_j$ independent. Testing powers of each generator of $A$ paired with a pure power of $t_b$ forces every $n_j$ to be killed by a power of that generator, since multiplying the $b_j$ by a pure power preserves independence.

In $A/J^{[q]}$ the first three variables act nilpotently, so vertex torsion is computed over $k[u,w]$ at $(u,w)$ in each internal degree $a$ in $x,y,z$. By the Kronecker presentation in Theorem~\ref{thm:original}, a right block of index $c$ gives a finite-length cokernel with Hilbert function $c-s$ for $0\le s<c$, while the other blocks give no torsion. Consequently,
\begin{equation}\label{eq:block}
h_{L_{b,\kappa}}(q)=E'_q+\sum_{a,c}M_a(c)\sum_{s=0}^{c-1}(c-s)\binom{a+\kappa s+b-1}{b-1}.
\end{equation}
\proofpart{ii} Since $a\le3q+1$ whenever a block occurs, the inner sum is $O_{b,\kappa}(c^{b+1}+q^{b-1}c^2)$. For large $c$ it is $\gg_{b,\kappa}c^{b+1}$, by restricting to $c/4\le s\le c/2$. Proposition~\ref{prop:spectral} supplies the lower bound from a central block, and Theorem~\ref{cor:moments} gives the upper bound for $b\ge4$, since $b+3<3(b+1)/2$.

\proofpart{iii} The formula and bounds were established above. All arguments persist under algebraic extension of $k$.
\end{proof}
For the periodic construction we need to separate $L_{b,\kappa}$ into two ideals with smaller torsion lengths.
\begin{lemma}\label{lem:split}
Write $L_{b,\kappa}=U+V$, where $U=(x\otimes t_i,y\otimes t_i)_i$ and $V=(z\otimes t_i)_i$. Then the following statements hold.
\begin{enumerate}
\item $h_U(q)+h_V(q)=O(q^{b+3})$, and both vertex torsion modules are supported in weights $n\le b(q-1)$.
\item For each fixed $C>0$, the mass of $H^0_{(C_{b,\kappa})_+}(C_{b,\kappa}/L_{b,\kappa}^{[q]})$ in weights $n<Cq$ is $O_C(q^{b+3})$.
\end{enumerate}
\end{lemma}
\begin{proof}
\proofpart{i} The sequence $x^q,y^q$ is regular in $A$, as is the element $z^q$. Indeed, $A/(x,y)\cong k[z,u,w]/(uz^4)$ has dimension two and $A$ is Cohen--Macaulay. Also $z\ne0$ in the domain $A$. The minimal primes of the first quotient are $(x,y,z)$ and $(x,y,u)$, while those of the second are $(z,w)$, $(z,x)$ and $(z,y)$. The element $u+w$ avoids all these primes. Since the quotients are Cohen--Macaulay, multiplication by $(u+w)\otimes t_1^\kappa$ is injective on their diagonals. Thus the vertex torsion for $U$ and $V$ is exactly the kernel of the corresponding surjection onto the diagonal of the quotient of $A$. The kernel computation of Lemma~\ref{lem:diagonal} gives the support and length bounds.

\proofpart{ii} The correction $E'_q$ in \eqref{eq:block} is $O(q^{b+3})$. Below weight $Cq$ the binomial factor is $O_C(q^{b-1})$ and at most $O_C(q)$ values of $s$ occur for each block. Since $c-s\le c$, Theorem~\ref{cor:moments} bounds the truncated sum by $O_C(q^bN_1(q))=O_C(q^{b+3})$.
\end{proof}
\subsection{Logarithmic and power growth}\label{subsec:growth}
\begin{proof}[Proof of Theorem~\ref{thm:growth}]
Take $R=(C_b)_{(C_b)_+}$ and $P=P_bR$. By Lemma~\ref{lem:diagonal}(i), $R$ is a normal Gorenstein local domain of dimension $b+3$ and $P$ is a height-two prime. The ring is excellent and $F$-finite, since it is essentially of finite type over $\mathbb F_2$. Localization at the vertex preserves the length of vertex torsion.

By \eqref{eq:block}, the torsion length is bounded above by
\[O\big(q^{b+3}+N_{b+1}(q)+q^{b-1}N_2(q)\big)\]
and below by a positive constant times $\sum_{a,c\ge4}c^{b+1}M_a(c)$. The contribution from indices less than four is $O(q^2)$ and does not affect the order of the moment.

\proofpart{i} Suppose $b=3$. By Theorem~\ref{cor:moments}(ii), $N_4(q)\asymp q^6\log q$ and $N_2(q)=O(q^4)$. It follows that $h_{P_3}(q)\asymp q^6\log q$. Dividing by $q^6$ gives the desired estimate.

\proofpart{ii} Suppose $b\ge4$. Again by Theorem~\ref{cor:moments}(ii), we have $N_{b+1}(q)\asymp q^{3(b+1)/2}$ and $q^{b-1}N_2(q)=O(q^{b+3})$. Since $3(b+1)/2>b+3$, dividing by $q^{b+3}$ gives the assertion.
\end{proof}

The block formula also applies for $\kappa=1$, giving the same growth estimates without the Cohen--Macaulay assertion.

For $b=1,2$ the same length formula applies and the ordinary diagonal is normal by the difference-grading argument. A contribution above weight $Lq$, for $L>5$, requires $c\ge(L-4)q$, because $a\le3q+1$ and the finite correction has linear support. For $0<j<4$ and $T\ge1$, the upper tail estimate of Proposition~\ref{prop:spectral}, integrated from $Tq$ to the maximal index, gives
\[\sum_{a,c\ge Tq}c^jM_a(c)\ll_j q^{j+2}T^{j-4}.\]
Here the term at the lower endpoint is bounded by $(Tq)^j$ times the tail count. Hence the normalized tail of the length is $O((L-4)^{b-3})$. The full normalized length is bounded by the moment estimates. Proposition~\ref{prop:tails} therefore gives finite convergence.
For a dyadic band $R\asymp q^\theta$ with $0<\theta<1$, Proposition~\ref{prop:intermediate} gives indices of order $q^{(3-\theta)/2}$. The band contributes a vanishing fraction of each full positive moment. Indeed, for $j<4$ compare with a band $R\asymp q$, for $j>4$ compare with a fixed band, and for $j=4$ compare with the $\asymp\log q$ bands in the fourth moment. The same conclusion holds for the diagonal lengths. With $L=q^{3/2}/\sqrt R\gg q$, the band contributes at most $O(R^2(L^{b+1}+q^{b-1}L^2))=O(R^2L^{b+1})$, which is a vanishing fraction of the moment of order $b+1$, including for $b=1$.

For the logarithmic example, $u^-_M(0,M)=u^+_M(0,M)=+\infty$ in the notation of \cite[Definition 2.1]{epsteiny}, with $M=R/P$. In contrast, with the convention that the epsilon multiplicity includes the factor $6!$, Cutkosky's theorem gives
\[\lim_{n\to\infty}n^{-6}\ell_R((P^n:\m^\infty)/P^n)=\varepsilon(P)/6!<\infty,\]
since an excellent normal local domain is analytically unramified.

The diagonal examples are not $F$-pure at the vertex. Every monomial in $uz^4+wh$ belongs to $(x^2,y^2,z^2,u^2,w^2)$, so Fedder's criterion \cite[Theorem 1.12]{Fed} excludes $F$-purity for $A$. The map given on auxiliary weight pieces by $a_n\mapsto a_n\otimes t_1^n$ is a split inclusion $A\to C_{b,\kappa}$, with retraction obtained by evaluating $t_1=1$ and $t_i=0$ for $i>1$. Both maps extend to vertex localizations. A Frobenius splitting of the diagonal would therefore induce a Frobenius splitting of $A$, a contradiction.

\section{Nonconvergence and prescribed growth}
We combine a periodic intersection on a Fermat septic with the diagonal estimates, then transfer to prime ideals.
\subsection{Periodic intersections}
\begin{lemma}\label{lem:intersection}
Let $S,D$ be finitely generated positively graded $k$-algebras with degree-zero part $k$, with $\HH_{S_+}(S)=0$. Let $J\subset D$ be $D_+$-primary, $U,V\subset S$ homogeneous ideals, and $f,g\subset D$ homogeneous ideals. Put
\[
 T=S\otimes_k D,\quad K=JT+fUT+gVT,\quad
 A_q'=D/J^{[q]},\quad F_q=f^{[q]}A_q',\quad G_q=g^{[q]}A_q'.
\]
If $u_q=\dim_k(F_q\cap G_q)$, then
\[
 h_K(q)=u_q h_{U+V}(q)
       +(\dim F_q-u_q)h_U(q)+(\dim G_q-u_q)h_V(q).
\]
The formula respects graded pieces, with shifts given by the degrees of the chosen basis vectors of $A_q'$. For principal ideals we use their generators in place of $f,g$.
\end{lemma}
\begin{proof}
The quotient is $(S\otimes A_q')/(U^{[q]}\otimes F_q+V^{[q]}\otimes G_q)$. Split $A_q'$ into its intersection, a complement to the intersection in each subspace, and a complement to their sum, using homogeneous vector-space complements. The respective summands of the quotient are copies of $S/(U+V)^{[q]}$, $S/U^{[q]}$, $S/V^{[q]}$, and $S$. The radical of the image of $S_+$ equals the radical of the image of $T_+$ in this quotient, since $D_+$ acts nilpotently. Taking lengths gives the formula, with zero contribution from the last summands.
\end{proof}

\begin{lemma}\label{lem:period}
Take
\[
 D=k[X,Y,Z]/(X^7+Y^7+Z^7),\quad J=(X^4,Y^4,Y^2Z^6),\quad
 f=X^3Y^2Z^3,\qquad g=X^2Z^6 .
\]
With the notation of Lemma~\ref{lem:intersection}, the following statements hold.
\begin{enumerate}
\item The ring $D$ is a geometrically normal and geometrically integral Gorenstein domain.
\item The dimensions of $F_q,G_q$ are bounded uniformly, and $u_{2^e}=\mathbf 1_{e\equiv1\ (3)}$.
\end{enumerate}
\end{lemma}
\begin{proof}
\proofpart{i} The projective plane curve is smooth over $\bar k$ by the partial derivatives and is geometrically integral because distinct positive-degree components meet in the projective plane. Its affine cone is normal by Serre's criterion and Gorenstein because it is a hypersurface. Also $J$ is $D_+$-primary, since its radical contains $X,Y$ and hence $Z$.

\proofpart{ii} In $E'=D/(X^{4q},Y^{4q})$ a basis is given by the monomials $X^iY^jZ^c$ with $i,j<4q$ and $c\le6$. The highest degree is $8q+4$. In degree $8q+n$, $0\le n\le4$, index the basis by $(a,b,c)$ with $0\le a,b<4q$, $0\le c\le6$, $a+b=c-2-n$, corresponding to $X^{4q-1-a}Y^{4q-1-b}Z^c$. These are all the degrees in which the images of $f^q,g^q$ can be nonzero. Put $H=Y^2Z^6$. Write $M_H,M_F,M_G$ for the matrices obtained by multiplying degree-$n$ monomials by $H^q,f^q,g^q$ in $E'$. For the multiplier $(X^xY^yZ^z)^q$ and column $X^iY^jZ^k$, write $zq+k=7m+r$, $0\le r<7$. The matrix entry in row $(a,b,c)$ is $\binom{m}{l}\bmod 2$ if
\[
 c=r,\qquad 7l=(4-x)q-1-a-i,\qquad
 yq+j+7(m-l)=4q-1-b,\qquad 0\le l\le m,
\]
and is zero otherwise. This follows from expanding $(X^7+Y^7)^m$.

For $q\ge8$ the row sets are independent of $q$. Replacing $q$ by $8q$ keeps the residue $r$, and changes $m$ to $m+zq$ and $l$ to $l+(4-x)q$. The exponent conditions and the residue condition are preserved. Indeed, $a+i,b+j\le4$ and hence, whenever these conditions hold, $l,m-l\ge0$ because $4-x\ge1$, $4-y\ge2$ and $q\ge8$. Moreover $m<q$ since $z\le6$ and $k\le4$. Lucas's theorem shows that the high binary digits contribute $\binom z{4-x}$, which is odd in each of the three cases $(x,y,z)=(0,2,6),(3,2,3),(2,0,6)$. Thus the matrices repeat after three Frobenius steps.

Here are the rank tuples $(r_H,r_{HF},r_{HG},r_{HFG})$, where subscripts indicate concatenation of the corresponding matrices.
\[
\begin{array}{c|ccc}
 n & q=8 & q=16 & q=32\\ \hline
0 & (1,2,2,3)&(1,2,2,3)&(1,2,2,3)\\
1 & (2,4,4,6)&(2,3,4,5)&(2,4,3,5)\\
2 & (2,4,3,5)&(2,3,4,5)&(2,3,3,4)\\
3 & (2,3,2,3)&(2,3,3,3)&(2,2,3,3)\\
4 & (1,1,1,1)&(1,1,1,1)&(1,1,1,1)
\end{array}
\]
Direct computation for $q=1,2,4$ gives the same tuples as for $q=8,16,32$, respectively. The table is obtained by binary Gaussian elimination on the displayed entries, enumerating $0\le i\le n$, $0\le j\le n-i$ and $k=n-i-j$ (Lucas's criterion gives the nonzero entries). In the quotient by $\operatorname{im} M_H$, the intersection dimension in degree $8q+n$ is $r_{HF}+r_{HG}-r_H-r_{HFG}$. Summing proves the periodic formula. Similarly, summing $r_{HF}-r_H$ and $r_{HG}-r_H$ gives $1\le\dim F_q\le6$ and $1\le\dim G_q\le6$.
\end{proof}

We will use the following dimension extension. For $r\ge0$ put $S_r=S[t_1,\ldots,t_r]$, $\mathfrak a=(t_1,\ldots,t_r)$ and $W_r=WS_r+\mathfrak a$ for $W=U,V,U+V$. Then
\[
 S_r/W_r^{[q]}\cong(S/W^{[q]})\otimes_k k[t_1,\ldots,t_r]/(t_1^q,\ldots,t_r^q).
\]
The second factor is killed by a power of its irrelevant ideal. Hence vertex torsion is the tensor product of the first factor's vertex torsion with this truncated polynomial ring. In particular, $h_{W_r}(q)=q^rh_W(q)$, and its graded pieces are obtained by shifts between $0$ and $r(q-1)$. The new ambient dimension is $\dim S+r$. If $S$ is a domain and $f,g\subset D_+$, then the radical of $K$ in Lemma~\ref{lem:intersection} is still $D_+T$.

\begin{proposition}\label{prop:gradedexample}
Let $d\ge12$ and $r=d-12$. Starting with $C_7$ and the ideals $U,V$ of Lemma~\ref{lem:split}, use $S_r,U_r,V_r$ in Lemma~\ref{lem:intersection} with the periodic data of Lemma~\ref{lem:period}. Then $T$ is a graded normal Gorenstein domain of dimension $d$, and $\sqrt K$ is a prime of height two. Moreover, the following statements hold.
\begin{enumerate}
\item $\displaystyle 0=\liminf_e a_e(T_{T_+},KT_{T_+})<\limsup_e a_e(T_{T_+},KT_{T_+})<\infty$.
\item For each $C>0$, the normalized torsion mass below degree $Cq$ tends to zero.
\end{enumerate}
\end{proposition}
\begin{proof}
The tensor product of geometrically integral, geometrically normal algebras over a field is a normal domain. Gorensteinness follows from flatness and the Gorenstein property of all fibres. Thus $T$ is normal Gorenstein of dimension $d$. Since $J$ is $D_+$-primary and $K\subseteq D_+T$, we have $\sqrt K=D_+T$, a prime of height two with quotient $S_r$. Lemmas~\ref{lem:diagonal}--\ref{lem:period} and the dimension extension give
\[
 h_K(q)=\mathbf 1_{e\equiv1\ (3)}q^{d-12}h_{P_7}(q)+O(q^{d-2}),\qquad h_{P_7}(q)\asymp q^{12}.
\]
\proofpart{i} Localization at the vertex preserves finite-length torsion and its length. Dividing the displayed identity by $q^d$ shows that the normalized lengths are bounded above and away from zero on the class $e\equiv1\pmod3$, and are $O(q^{-2})$ on the other two classes. This proves (i).

\proofpart{ii} All shifts in Lemma~\ref{lem:intersection} and the dimension extension are nonnegative and $O(q)$. By Lemma~\ref{lem:split}, the separate terms and the $P_7$ term below weight $Cq$ therefore contribute $O_C(q^{d-2})$ in total. The maximal-index bound gives support in weights at most $C_1q^{3/2}$. On the active class, a central index $c_q\gg q^{3/2}$ contributes $\gg c_q^8\gg q^{12}$ in weights at least $c_1q^{3/2}$ by restricting \eqref{eq:block} to $c_q/4\le s\le c_q/2$. After the dimension extension this contributes $\gg q^d$. The comparable auxiliary weights and standard degrees of the generators preserve these bounds up to constants.
\end{proof}

\subsection{Prime transfer}

\begin{proposition}\label{prop:prime}
Let $(R,\m,k)$ be an excellent $F$-finite normal Gorenstein local domain of dimension $d$, and $I=(a_1,\ldots,a_s)$ an ideal with prime radical $L$ of height at least two. There is an excellent $F$-finite normal Gorenstein local domain $R'$ of dimension $d$, a prime $P'$ with $\operatorname{ht}P'=\operatorname{ht}L$, and a power $Q=p^h$ such that
\[
 a_{e+h}(R',P')=Q^{s-d}a_e(R,I)\qquad(e\ge0).
\]
\end{proposition}
\begin{proof}
Choose $Q$ with $L^{[Q]}\subset I$. For an $s\times s$ matrix $\mathbf T$ of independent indeterminates let $A_0=R[\mathbf T]_{\m R[\mathbf T]}$ and set
\[
 R'=A_0[Z_1,\ldots,Z_s]/(Z_i^Q-\textstyle\sum_j T_{ij}a_j:1\le i\le s).
\]
The polynomial localization $A_0$ is Gorenstein of dimension $d$ by flatness and its field closed fibre. The monic equations form a regular sequence and make $R'$ free of rank $Q^s$ over $A_0$. The closed fibre is a truncated polynomial algebra over $k(\mathbf T)$, hence $R'$ is local with that residue field. The regular sequence presentation gives the Gorenstein property. Excellence and $F$-finiteness follow from permanence under finite type extension and localization. If $\mathfrak p'\in\operatorname{Spec}R'$ has height at most one, then $\mathfrak p=\mathfrak p'\cap R$ has height at most one by flat going down. Choose $a_j\notin\mathfrak p$ since $\operatorname{ht}L\ge2$. After localizing at $R\setminus\mathfrak p$, the equations eliminate all $T_{ij}$ for this fixed $j$. Thus $R'_{\mathfrak p'}$ is a localization of a polynomial ring over the regular local ring $R_{\mathfrak p}$, and is regular. As $R'$ is Gorenstein, Serre's criterion shows that it is normal, hence a domain.

The ideal $P'=LR'+(Z_1,\ldots,Z_s)$ has quotient $A_0/LA_0$, a domain. The polynomial localization has $\operatorname{ht}(LA_0)=\operatorname{ht}L$ by its field fibre at $L$. Finite flatness, going down and incomparability give $\operatorname{ht}P'=\operatorname{ht}L$. The matrix $\mathbf T$ is invertible over $A_0$ because its determinant is nonzero over the residue field. Raising the defining relations to the $q$th power and using $L^{[Q]}\subset I$ gives $(P')^{[Qq]}=I^{[q]}R'$. Local cohomology commutes with the flat base changes, and the extended maximal ideals have radical the new maximal ideals. Length is preserved from $R$ to $A_0$ and multiplied by $Q^s$ from $A_0$ to $R'$, by applying these extensions to a composition series. The equality follows on dividing by $(Qq)^d$.
\end{proof}

\subsection{Positive lower limits}
\begin{proposition}\label{prop:positive}
For every integer $d\ge13$ and real number $K_0>1$, there exists an excellent $F$-finite normal Gorenstein local domain $R$ of characteristic two and dimension $d$ with a height-two prime $P$ such that
\[
 0<\liminf_e a_e(R,P)<\limsup_e a_e(R,P)<\infty,\qquad
 \limsup_e a_e(R,P)>K_0\liminf_e a_e(R,P).
\]
\end{proposition}
\begin{proof}
Take $r=d-13$. Starting from $S=C_7$ and its ideals in Lemma~\ref{lem:split}, form $S_r,U_r,V_r$ as above. Write $S=S_r$, $U=U_r$, $V=V_r$ and $P=U+V$. Keep $D,J,f,g$ unchanged. Write $A'_q=D/J^{[q]}$, $F_q=f^qA'_q$, $G_q=g^qA'_q$ and $u_q=\dim_k(F_q\cap G_q)$. Choose constants $c_0,C_0>0$ with $c_0\le q^{-12}h_{P_7}(q)\le C_0$ for large $q$, and an integer $N$ with $Nc_0>6K_0 C_0$. Put $T'=S\otimes_k D[t]$ with $t$ of degree one and
\[I'=JT'+fUT'+gVT'+t^N fVT'+t^{N+1}(f,g)T'.\]
Then $\dim T'=d$ and $\sqrt{I'}=D_+T'$ is prime of height two. Consider the quotient by $(I')^{[q]}$ as a direct sum by $t$-degree. For $0\le i<Nq$ its component is $(S\otimes_k A'_q)/(U^{[q]}\otimes_k F_q+V^{[q]}\otimes_k G_q)$. For $Nq\le i<(N+1)q$ the component is given by the same expression with $G_q$ replaced by $F_q+G_q$. For $i\ge(N+1)q$ the component is $S\otimes_k(A'_q/(F_q+G_q))$, which has no $S_+$-torsion. Thus the $S_+$-torsion of the quotient is killed by $t^{(N+1)q}$. Since $D_+$ acts nilpotently, this torsion is precisely the vertex torsion.

Lemma~\ref{lem:intersection} shows that the coefficient of $h_P(q)$ in the length is $Nqu_q+q\dim F_q$. The other coefficients are $O_N(q)$. As $h_P(q)=q^rh_{P_7}(q)$ and $h_U(q)+h_V(q)=O(q^{10+r})$, it follows that
\[
 q^{-d}h_{I'}(q)=(Nu_q+\dim F_q)q^{-12}h_{P_7}(q)+O_N(q^{-2}).
\]
Since $\dim F_q\ge1$ and $u_q\le1$, the lower limit is at least $c_0$ and the upper limit is finite. On the inactive classes the upper bound is $6C_0+o(1)$, whereas on the active class the lower bound is $Nc_0+o(1)$. Writing $L_-$ and $L_+$ for the two limits, we have $L_+\ge Nc_0>6K_0C_0\ge K_0L_->0$. The vertex ring is excellent, $F$-finite, normal and Gorenstein by the tensor product argument above. Proposition~\ref{prop:prime} gives the required prime and preserves the ratio.
\end{proof}
For the graded example, $\beta=\delta_-=0<\delta_+$ in Proposition~\ref{prop:tails} for both cutoffs. Indeed, if $D_0$ is the largest weight of a homogeneous generator, every monomial of weight at least $D_0Cq$ uses at least $Cq$ generators. Hence the ideal of elements of weight at least $D_0Cq$ is contained in $(T_+)^{Cq}$, and the local truncated length is bounded by the corresponding degree-truncated length. Furthermore, \eqref{eq:sat-increment} gives $D_q\le-\eta q^d$ for some $\eta>0$ on the active congruence class, because there $a_e$ is bounded below by a positive constant while $a_{e+1}=O(q^{-2})$. After prime transfer, the same conclusion holds with a changed constant and shifted congruence class. In particular, no finite real linear combination of ordinary Hilbert--Kunz functions of fixed primary ideals can approximate the generalized Hilbert--Kunz function of this prime to $o(q^d)$, since division by $q^d$ and Monsky's theorem would give a limit. Compare \cite[Theorem 2.1]{vraciu}. The endpoints are the relative invariants $u_N^\pm(0,N)$ in \cite[Definition 2.1]{epsteiny} for $N=R/P$.
\subsection{Prescribed growth orders}
\begin{corollary}\label{cor:orders}
Consider excellent $F$-finite normal Gorenstein local domains $R$ of characteristic two with height-two primes $P$. The following statements hold.
\begin{enumerate}
\item For every $d\ge13$, there is such a pair $(R,P)$ of dimension $d$ for which the normalized lengths have order $q^{1/2}$ on one congruence class of $e$ modulo three and $q^{-2}$ on the other two.
\item For any half-integers $0\le A_0<B_0$ and every $d\ge2B_0+18$, there is such a pair $(R,P)$ of dimension $d$ for which the normalized lengths have order $q^{B_0}$ on one congruence class of $e$ modulo three and order $q^{A_0}$ on the other two classes.
\end{enumerate}
\end{corollary}
\begin{proof}
\proofpart{i} Use $S=C_m$ for $m\ge4$ in the periodic construction. The separate lengths satisfy $h_U(q),h_V(q)\asymp q^{m+3}$. For the lower bound restrict the kernel formula of Lemma~\ref{lem:diagonal} to $5q/4\le n\le4q/3$. The first factor contains $x^q A_{n-q}$ or $z^q A_{n-q}$, of dimension $\gg q^3$ by the weighted Hilbert series and the fact that $A$ is a domain. The second factor contains $\gg q^{m-1}$ monomials all of whose exponents are less than $q$. Indeed, choose the first $m-1$ exponents in intervals of sufficiently small fixed length proportional to $q$ centered at $n/m$, and determine the last exponent by the total degree $n$. Summing over the interval gives the lower bound for each separate length. The upper bound is Lemma~\ref{lem:split}. The two principal images in the septic quotient are nonzero by the rank table. Thus the normalized orders are $q^{-2}$ off the active class and $q^{(m-7)/2}$ on it. Taking $m=8$ gives (i) in dimension thirteen.

\proofpart{ii} Replace $C_m$ by $C_m\otimes_k C_n$ and $U,V$ by $U+P_n,V+P_n$ (extended ideals). Vertex torsion of an exterior tensor product $M\otimes_k N$ is the tensor product of vertex torsions, since the torsion for the sum of support ideals is the intersection of $H^0_{(C_m)_+}(M)\otimes_k N$ and $M\otimes_k H^0_{(C_n)_+}(N)$. This equality follows by choosing vector-space complements. Both normalized orders are therefore multiplied by $h_{P_n}(q)/q^{n+3}\asymp q^{(n-3)/2}$. Taking $m=2(B_0-A_0)+3$ and $n=2A_0+7$ gives dimension $m+n+8=2B_0+18$ and the required orders.

The dimension extension preceding Proposition~\ref{prop:gradedexample} preserves both normalized orders, so (i) and (ii) hold in all the indicated dimensions. The radical remains the extended vertex ideal of $D$, and Proposition~\ref{prop:prime} gives the primes.
\end{proof}
\begin{proof}[Proof of Theorem~\ref{thm:main}]
\proofpart{i} Apply Proposition~\ref{prop:prime} to the vertex localization in Proposition~\ref{prop:gradedexample}. The latter also gives the graded assertion.

\proofpart{ii} This is Proposition~\ref{prop:positive}.

\proofpart{iii} By Corollary~\ref{cor:orders}(i), the inactive classes tend to zero and the active class tends to infinity.

\proofpart{iv} Apply Corollary~\ref{cor:orders}(ii) with $A_0=0$ and $B_0=1/2$. The inactive classes are bounded above and away from zero, while the active class tends to infinity. Here $2B_0+18=19$.

In the periodic constructions one may take $Q=8$ in Proposition~\ref{prop:prime}, since $X^8,Y^8,Z^8\in J$ (use $Z^7=X^7+Y^7$). The transferred prime examples have residue fields that are rational function fields over $\F_2$.
\end{proof}
\subsection{Further examples and dimension bounds}
Without normality, a one-dimensional periodic factor yields smaller examples and variants with exact zeros.

\begin{remark}[A dimension-nine domain]
The one-dimensional graded domain
\[
 D_1=k\oplus\langle 1,\theta\rangle_k t\oplus t^2\F_{16}[t],
 \quad \theta^4+\theta+1=0
\]
gives a smaller example among domains. Use $J=(t^2,\theta t^2)$, $f=\theta^2t^2$ and $g=\theta^3t^2$ in $D_1$. The quotient by $J^{[q]}$ vanishes in degrees $\ge2q+2$. In degree $2q$ the images of $f^q$ and $g^q$ are independent, since Frobenius maps the basis $(1,\theta,\theta^2,\theta^3)$ to a basis. In degree $2q+1$ the coefficient space is $\F_{16}/(W+\theta^q W)$ with $W=\langle1,\theta\rangle_k$. This quotient vanishes for odd $e$, since then $\theta^q$ equals $\theta^2$ or $\theta^2+1$. For even $e$, $\theta^q$ equals $\theta$ or $\theta+1$ and $W+\theta^qW=\langle1,\theta,\theta^2\rangle_k$. Each principal ideal has nonzero image in this one-dimensional space since $\theta^{3q}$ has nonzero $\theta^3$ coefficient, and so does $\theta^{2q}\theta$. Thus $u_{2^e}=\mathbf 1_{e\equiv0\ (2)}$ and both principal ideals have bounded dimension. The ring $D_1$ is finite over $k[t]$. Taking $S=C_5$ gives $h_{P_5}(q)\asymp q^9$, with separate errors of order $q^8$, by Lemmas~\ref{lem:diagonal} and \ref{lem:split}. Now $\dim S\otimes D_1=9$, and the tensor product is a domain by geometric integrality of $S$. Lemma~\ref{lem:intersection} gives bounded nonconvergence at its vertex. The radical of the ideal is prime of height one. Applying the dimension extension preceding Proposition~\ref{prop:gradedexample} gives bounded oscillation in every dimension $d\ge9$, retaining height one for the radical.
\end{remark}

Independent tensor factors also give examples with exact zeros. For dimension fifteen take the one-dimensional factor $D_1$ of the dimension-nine example, $B=C_4$, $P=P_4$, $S=B^{\otimes2}$, $U=P_1$, $V=P_2$ (subscripts indicate the tensor factor). Vertex torsion commutes with exterior tensor products over the field, by intersecting the torsion spaces for the separate irrelevant ideals. Hence $h_U=h_V=0$ and $h_{U+V}=h_P^2$. The normalized sequence is exactly $\mathbf 1_{2\mid e}h_P(q)^2/q^{15}$. For dimension thirty take the septic, $S=B^{\otimes4}$, $U=P_1+P_2$, $V=P_3+P_4$. The same argument gives exactly $\mathbf 1_{e\equiv1\ (3)}h_P(q)^4/q^{30}$. Since $h_P(q)\asymp q^{15/2}$, both examples have a finite positive upper limit. The second ambient ring is normal Gorenstein. Its ideal has radical $D_+T$ of height two. The dimension extension preserves these normalized formulas in every larger dimension. In the septic case Proposition~\ref{prop:prime} gives a height-two prime in each dimension $d\ge30$ whose normalized lengths are eventually exactly zero off one congruence class and bounded above and away from zero on that class.

In dimensions nine through eleven the particular products $C_m\otimes D$ with the septic ($m=4,5,6$) have normalized limit zero. Their active exponents are respectively $-3/2,-1,-1/2$, and the other classes have order $q^{-2}$. These computations concern the specified products. A sufficient replacement in dimension eleven is a geometrically normal, geometrically integral Gorenstein graded algebra $S$ of dimension nine over $\mathbb F_2$ with homogeneous ideals $U,V$ satisfying $h_U+h_V=o(q^{11})$, $h_{U+V}=O(q^{11})$ globally and $h_{U+V}\gg q^{11}$ on $e\equiv1\pmod3$. Lemmas~\ref{lem:intersection} and \ref{lem:period} would give bounded oscillation in $S\otimes D$, and Proposition~\ref{prop:prime} would give a height-two prime after localization and transfer. The nine-dimensional amplifier with these properties has yet to be constructed.

\section{Limiting distributions and polarization}
For ordinary powers of arbitrary ideals, generalized Hilbert functions and multiplicity sequences have been studied by Polini and Xie \cite{PX14} and by Polini, Trung, Ulrich, and Validashti \cite{PTUV20}, respectively. Density functions for filtrations of graded ideals and their relation to asymptotic multiplicities have recently been studied by Das and Truong \cite{DT}. Here we consider measures arising from Frobenius powers rather than ordinary ideal filtrations. We prove vague convergence away from the zero-index axis, compare polarizations, and discuss the possible lower and upper limits.

Write $B_b=k[t_1,\ldots,t_b]$, $J=(x,y,z)A$, and $G_q^{(b)}=G_q^{(b,1)}$ for the normalized length on the ordinary diagonal, where all five variables of $A$ have weight one. For $b\ge1$ put
\[F_b(a,c)=\sum_{s=0}^{c-1}(c-s)\binom{a+s+b-1}{b-1}.\]
To study the lower moments and changes of weight, we consider the finite positive measures
\[\mu_q=q^{-2}\sum_{a,c}M_a(c)\delta_{(a/q,c/q)}.\]
\begin{theorem}\label{thm:vague}
Write $F=F_3$. Then the following statements hold.
\begin{enumerate}
\item The restrictions of $\mu_q$ to $\mathbb R\times(0,\infty)$ converge vaguely as $q$ runs through the powers of two.
\item For every continuous compactly supported cutoff $\chi$ on $[0,\infty)$ the weighted sums
\[
 q^{-6}\sum_{a,c} M_a(c)F(a,c)\chi(c/q)
\]
have a finite limit. In particular each sharp truncation $c\le Cq$ has a limit provided the limiting weighted measure gives zero mass to the line $c/q=C$ in rescaled coordinates.
\end{enumerate}
\end{theorem}
\begin{proof}
\proofpart{i} Give $A$ its bidegrees $(1,0)$ on $x,y,z$ and $(0,1)$ on $u,w$. Write $h_q(a,b)=\dim(A/J^{[q]})_{a,b}$ and
\[
 \nu_q=q^{-4}\sum_{a,b}h_q(a,b)\delta_{(a/q,b/q)} .
\]
We first show that $\nu_q$ converges against compactly supported Lipschitz functions. In every fixed rescaled box the unnormalized dimensions sum to $O(q^4)$ by the ordinary Hilbert function of $A$. The half-integer bigraded module $F_*A$ is finite of rank sixteen. Indeed the fraction field is the rational function field in $x,y,z,w$, since the equation eliminates $u$. Its sixteen square-basis monomials with exponents zero or one give a homogeneous injection of a sum $L$ of sixteen shifted copies of $A$ into $F_*A$. The torsion cokernel is killed by a nonzero homogeneous element $d$ obtained by choosing homogeneous annihilators of finitely many homogeneous torsion generators and taking their product. Multiplication by $d$ gives an injection in the opposite direction with a fixed degree shift. Both cokernels have dimension at most three.

Reduce both maps modulo $J^{[q]}$. Right exactness bounds the dimension of each target component by the dimension of the corresponding source component plus the dimension of the cokernel component. Summed over a box of side $O(q)$, each error is $O(q^3)$, already before reducing the cokernel, by its ordinary cumulative Hilbert function (clear the fixed fractional shifts). For a nonnegative compactly supported Lipschitz test function $g$, a fixed shift of the grading changes the weighted sum by $O_g(q^3)$, by the box bound and the Lipschitz estimate. On the Frobenius side reduction gives $F_*(A/J^{[2q]})$ with both degrees halved. The two inequalities therefore give
\[
 \left|\nu_{2q}(g)-\nu_q(g)\right|=O_g(q^{-1}).
\]
The dyadic errors are summable. Taking positive and negative parts and uniform approximation on compact sets, using the local mass bound, give convergence for every continuous compactly supported test.

Let $N_a(t)$ be the kernel dimension in parameter degree $t$ at target degree $a$. For $t\ge0$, rank-nullity for the coefficient map gives exactly
\[
 N_a(t)=(t+1)\dim_k(E_q)_{a-4}-(t+2)\dim_k(E_q)_a+h_q(a,t+1).
\]
Each generator of degree $c$ contributes $\max(0,t-c+1)$ to $N_a(t)$. Taking the second difference yields
\[M_a(c)=h_q(a,c+1)-2h_q(a,c)+h_q(a,c-1)\quad(c\ge2).\] Let $\phi$ be smooth and compactly supported away from $c/q=0$. Discrete summation by parts twice gives
\[
 \mu_q(\phi)=\nu_q(\partial_2^2\phi)+O_\phi(q^{-1}).
\]
Taylor's formula for the centered second difference and the local mass bound give the error. This proves convergence for smooth tests. Proposition~\ref{prop:spectral} gives $\mu_q(1)=O(1)$, including the indices of value zero. Uniform approximation now gives convergence for all continuous compactly supported tests on $\mathbb R\times(0,\infty)$. The limiting functional is positive and bounded in the supremum norm, so the Riesz representation theorem gives a finite Radon measure on this open half-plane.

\proofpart{ii} For bounded rescaled coordinates, the Riemann sums
\[q^{-4}F(a,c)=\frac1q\sum_{i=0}^{c-1}(c/q-i/q)q^{-2}\binom{a+i+2}{2}\]
converge uniformly to
\[K(s,r)=\int_0^r\frac{(r-v)(s+v)^2}{2}\,dv=\frac{s^2r^2}{4}+\frac{sr^3}{6}+\frac{r^4}{24},\]
where $s=a/q$ and $r=c/q$. Internal degrees satisfy $0\le a\le3q+1$. The bound on $\mu_q(1)$ and $K(s,r)=O(r^2)$ near zero allow removal of a neighborhood of the axis at arbitrarily small weighted cost. Applying vague convergence proves the cutoff statement. Continuous majorants and minorants give the assertion at continuity thresholds.
\end{proof}

\subsection{Changing the polarization}
\begin{theorem}\label{thm:polarization}
Let $\kappa\ge2$ be a fixed integer. Then the following statements hold.
\begin{enumerate}
\item $G_q^{(3,\kappa)}-\kappa^2G_q^{(3)}\longrightarrow L_\kappa\in\mathbb R$.
In particular, the logarithmic leading coefficient exists for one six-dimensional polarization if and only if it exists for the other, with ratio $\kappa^2$.
\item $G_q^{(4,\kappa)}=\kappa^3G_q^{(4)}+O_\kappa(1+\log q)\asymp\sqrt q$.
\end{enumerate}
\end{theorem}
\begin{proof}
Write
\[F_{b,\kappa}(a,c)=\sum_{s=0}^{c-1}(c-s)\binom{a+\kappa s+b-1}{b-1}.\]
\proofpart{i} For $b=3$ the normalized finite correction in \eqref{eq:block} equals
\[q^{-6}\sum_{a,v}(\dim_k A_{a,v}-h_q(a,v))\dim_k(B_3/(t_i^q)_i)_{a+\kappa v}.\]
By inclusion--exclusion the last factor divided by $q^2$ is uniformly within $O(q^{-1})$ of $\rho((a+\kappa v)/q)$, where
\[\rho(t)=\frac12\sum_{i=0}^3(-1)^i\binom3i(t-i)_+^2.\]
Its support is contained in the fixed rescaled triangle $a+\kappa v\le3q$. The bigraded Hilbert-measure argument in the proof of Theorem~\ref{thm:vague} applies to both $h_q(a,v)$ and $\dim_k A_{a,v}$, the latter by taking $J=0$. Since $\rho$ is continuous and the measures have bounded mass on this triangle, the normalized finite correction converges.

The Riemann-sum limit of $q^{-4}F_{3,\kappa}(a,c)$ on bounded sets is
\[K_\kappa(s,r)=\frac{s^2r^2}{4}+\frac{\kappa sr^3}{6}+\frac{\kappa^2r^4}{24}.\]
Using $\sum_{i=0}^{c-1}(c-i)i^2=(c^4-c^2)/12$, the exact coefficient of the pure fourth-degree term in $c$ is $\kappa^2/24$. Thus it cancels in $F_{3,\kappa}-\kappa^2F_{3,1}$. The normalized difference is $O_\kappa(1+r^3)$ and converges locally uniformly to $K_\kappa-\kappa^2K_1$, which vanishes at $r=0$. Proposition~\ref{prop:spectral} gives $\int_{r>T}r^3\,d\mu_q\ll T^{-1}$ for $T\ge1$. The bound $\mu_q(1)=O(1)$ controls the contribution near zero, as in Theorem~\ref{thm:vague}. By first truncating to a compact set and then removing the truncations, vague convergence proves convergence of the difference of the block sums. Together with convergence of the finite corrections, this proves the first limit. Dividing by $\log q$ gives the equivalence of the existence of the logarithmic leading coefficients and the asserted factor $\kappa^2$.

\proofpart{ii} For $b=4$ the coefficient of the pure fifth-degree term in $c$ is $\kappa^3/120$. Expanding the binomial factor and summing powers of the parameter degree gives
\[F_{4,\kappa}-\kappa^3F_{4,1}=O_\kappa(qc^4+q^2c^3+q^3c^2+q^3c).\]
After summation against $M_a(c)$ and division by $q^7$, Theorem~\ref{cor:moments} bounds this expression by $O_\kappa(1+\log q)$. The normalized finite corrections are bounded by Lemma~\ref{lem:diagonal}. The growth orders follow from Theorem~\ref{thm:growth} and the block formula.
\end{proof}
The Gorenstein polarizations have comparison factors sixteen in dimension six and 125 in dimension seven.
\subsection{Prescribed endpoints for saturation lengths of families}

For fixed ideals and local rings essentially of finite type over finite fields there are at most countably many pairs of extended lower and upper limits, since finite presentations, localizing primes and ideal generators can all be specified by finite lists over countable rings. Thus even allowing dimension and characteristic to vary, this class cannot realize $(0,b)$ for every real $b>0$.

For $p$-families all ordered endpoints $0\le a\le b\le\infty$ occur on one regular surface. In $R=\mathbb F_p[[x,y]]$ set $J_q=x(x^{p-1},y^{n_e})$ for arbitrary positive integers $n_e$. Both generators of $J_q^{[p]}$ are multiples of $x^p$, so $J_q^{[p]}\subseteq J_{pq}$. Saturation gives $(x)$ since the inner ideal is primary and $R/(x)$ has positive depth. The torsion length is exactly $(p-1)n_e$. Given finite nonnegative $c_e$ with the desired extended lower and upper limits, take $n_e=\max(1,\lceil q^2c_e/(p-1)\rceil)$. The normalized lengths differ from $c_e$ by at most $(p-1)/q^2$. The finite real values of the upper limits in the bounded fixed-prime examples are not determined by their growth estimates.

\begin{remark}\label{rem:polini}
Let $(R,\m,k)$ be an $F$-finite local domain of dimension $d>0$ and $I$ a proper ideal. For a finite $R$-module $M$, let
\[
 H_{I,M}(n)=\sum_{t=0}^n\len_R\left(H^0_\m(I^tM/I^{t+1}M)\right)
\]
be the generalized Hilbert--Samuel function of Polini and Xie \cite[Section 2]{PX14}, and write $H_I=H_{I,R}$. For $\dim M=d$, let $j_0(I,M)/d!$ be the coefficient of $n^d$ in its eventual polynomial and put $j_0(I)=j_0(I,R)$. Then
\[
 q^{-d}H_{I^{[q]}}(0)=a_e(R,I),\qquad j_0(I^{[q]})=q^d j_0(I).
\]
Indeed, the first equality follows from the definition. For the second, use $I^tF_*^eR=F_*^e((I^{[q]})^t)$ and the length formula in Section 2 to obtain
\[H_{I,F_*^eR}(n)=q^\alpha H_{I^{[q]}}(n),\]
where $\alpha=\log_p[k:k^p]$. Comparing the coefficients of $n^d$ and using the associativity formula for $j$-multiplicity \cite[Section 3]{NU10}, we have
\[q^\alpha j_0(I^{[q]})=j_0(I,F_*^eR)=q^{d+\alpha}j_0(I).\]
If $k$ is finite, the associativity formula applies after the flat local extension $R\to R[X]_{\m R[X]}$, which preserves these lengths and ranks. In particular, the normalized $j$-multiplicity is constant, although the normalized value at zero need not converge by Theorem~\ref{thm:main}. Moreover, for the pairs $(R,P)$ in Theorem~\ref{thm:growth},
\[
\lim_{e\to\infty}\lim_{n\to\infty}\frac{H_{P^{[q]}}(n)}{q^dn^d}
=\frac{j_0(P)}{d!},\qquad
\lim_{n\to\infty}\lim_{e\to\infty}\frac{H_{P^{[q]}}(n)}{q^dn^d}=\infty.
\]
The first equality follows from the formula for $j_0(P^{[q]})$. The second follows from $H_{P^{[q]}}(n)\ge H_{P^{[q]}}(0)$ and $a_e(R,P)\to\infty$. Thus the two limits do not commute.
\end{remark}

\paragraph{Open questions.} It remains open whether the logarithmic leading coefficient exists, whether bounded nonconvergence for a height-two prime can occur below dimension twelve or over a perfect residue field, and whether the extended convergence theorem holds for $F$-pure domains of zero $F$-signature. In an $F$-finite $F$-pure ring a Frobenius splitting induces an injection $H_q\to F_*H_{pq}$. Thus a nonzero torsion length cannot be followed by a zero torsion length, although this does not rule out oscillation of the normalized lengths. The fixed-prime constructions in this paper do not prescribe either endpoint exactly.


\begin{thebibliography}{TT26}
\bibitem[AL03]{AL} I. M. Aberbach and G. J. Leuschke,
\emph{The $F$-signature and strong $F$-regularity}, Math. Res. Lett. \textbf{10} (2003), 51--56.
\bibitem[BNS+24]{BNS} L. Borevitz, N. Nader, T. J. Sandstrom, A. Shapiro, A. Simpson, and J. Zomback, \emph{On localization of tight closure in line-$S_4$ quartics}, J. Pure Appl. Algebra \textbf{228} (2024), no. 9, 107682.
\bibitem[BC18]{BC} H. Brenner and A. Caminata,
\emph{Generalized Hilbert--Kunz function in graded dimension 2}, Nagoya Math. J. \textbf{230} (2018), 1--17.
\bibitem[Cut15]{cutkosky} S. D. Cutkosky, \emph{Asymptotic multiplicities}, J. Algebra \textbf{442} (2015), 260--298.
\bibitem[DT26]{DT} S. Das and H. L. Truong, \emph{Density functions for filtrations of graded ideals}, preprint (2026), arXiv:2609.18335.
\bibitem[DS20]{DS} H. Dao and I. Smirnov,
\emph{On the generalized Hilbert--Kunz function and multiplicity}, Israel J. Math. \textbf{237} (2020), 155--184.
\bibitem[DW16]{DW} H. Dao and K.-i. Watanabe, \emph{Some computations of the generalized Hilbert--Kunz function and multiplicity}, Proc. Amer. Math. Soc. \textbf{144} (2016), 3199--3206.
\bibitem[D09]{dimone} T. T. Dinh, \emph{Growth of primary decompositions of Frobenius powers of ideals}, J. Algebra \textbf{321} (2009), 829--846.
\bibitem[EY17]{epsteiny} N. Epstein and Y. Yao, \emph{Some extensions of Hilbert--Kunz multiplicity}, Collect. Math. \textbf{68} (2017), 69--85.
\bibitem[Fed83]{Fed} R. Fedder, \emph{$F$-purity and rational singularity}, Trans. Amer. Math. Soc. \textbf{278} (1983), 461--480.
\bibitem[Gan59]{Gant} F. R. Gantmacher, \emph{The Theory of Matrices}, vol. II, Chelsea, New York, 1959.
\bibitem[HJ18]{HJ} D. J. Hern\'andez and J. Jeffries,
\emph{Local Okounkov bodies and limits in prime characteristic}, Math. Ann. \textbf{372} (2018), 139--178.
\bibitem[KPU20]{KPU20} A. R. Kustin, C. Polini, and B. Ulrich, \emph{Degree bounds for local cohomology}, Proc. London Math. Soc. (3) \textbf{121} (2020), 1251--1267.
\bibitem[Mon83]{Monsky} P. Monsky,
\emph{The Hilbert--Kunz function}, Math. Ann. \textbf{263} (1983), 43--49.
\bibitem[Mon98]{Line} P. Monsky, \emph{Hilbert--Kunz functions in a family: line-$S_4$ quartics}, J. Algebra \textbf{208} (1998), 359--371.
\bibitem[NU10]{NU10} K. Nishida and B. Ulrich, \emph{Computing $j$-multiplicities}, J. Pure Appl. Algebra \textbf{214} (2010), 2101--2110.
\bibitem[PTUV20]{PTUV20} C. Polini, N. V. Trung, B. Ulrich, and J. Validashti, \emph{Multiplicity sequence and integral dependence}, Math. Ann. \textbf{378} (2020), 951--969.
\bibitem[PX14]{PX14} C. Polini and Y. Xie, \emph{Generalized Hilbert functions}, Comm. Algebra \textbf{42} (2014), 2411--2427.
\bibitem[SVdB97]{svdb} K. E. Smith and M. Van den Bergh, \emph{Simplicity of rings of differential operators in prime characteristic}, Proc. London Math. Soc. (3) 75 (1997), 32--62.
\bibitem[TT26a]{coeff} T. N. Trung and H. L. Truong,
\emph{Hilbert--Kunz multiplicities of powers of ideals and normalized Hilbert coefficients}, preprint (2026), \href{https://arxiv.org/abs/2610.28881}{arXiv:2610.28881}.
\bibitem[TT26b]{TT} T. N. Trung and H. L. Truong,
\emph{Superlinear regularity of Frobenius powers on a normal hypersurface}, preprint (2026), \href{https://arxiv.org/abs/2611.12008}{arXiv:2611.12008}.
\bibitem[Tru26]{nodal} H. L. Truong,
\emph{Monsky's nodal cubic and the arithmetic of Frobenius invariants}, preprint (2026), \href{https://arxiv.org/abs/2611.30790}{arXiv:2611.30790}.
\bibitem[Tuc12]{Tucker} K. Tucker,
\emph{$F$-signature exists}, Invent. Math. \textbf{190} (2012), 743--765.
\bibitem[Vra00]{V00} A. Vraciu, \emph{Local cohomology of Frobenius images over graded affine algebras}, J. Algebra \textbf{228} (2000), 347--356.
\bibitem[Vra16]{vraciu} A. Vraciu, \emph{An observation on generalized Hilbert--Kunz functions}, Proc. Amer. Math. Soc. \textbf{144} (2016), 3221--3229.
\bibitem[Yao05]{Yao} Y. Yao, \emph{Modules with finite $F$-representation type}, J. London Math. Soc. (2) \textbf{72} (2005), 53--72.
\end{thebibliography}
\end{document}